\documentclass[11pt,a4paper]{article}

\usepackage[margin=1in]{geometry}
\usepackage{amsmath}
\usepackage{amsfonts}
\usepackage{amssymb}
\usepackage{graphicx}
\usepackage{subcaption}
\usepackage{xcolor}
\usepackage{tikz}
\usepackage[numbers,sort&compress]{natbib}
\usepackage[hidelinks]{hyperref}

\newcommand{\bv}[1]{\mathbf{#1}}
\newcommand{\dd}{\mathrm{d}}
\newcommand{\x}{\bv{x}}

\newcommand{\rc}{\bv{r}}
\newcommand{\surf}{\bv{S}}
\newcommand{\no}{\bv{n}_f}

\newcommand{\tanhat}{\hat{\bv{t}}}
\newcommand{\norhat}{\hat{\bv{n}}}
\newcommand{\binorhat}{\hat{\bv{b}}}
\newcommand{\erho}{\hat{\bv{e}}_{\rho}}
\newcommand{\curvature}{\kappa}
\newcommand{\torsion}{\tau}
\newcommand{\thetators}{\theta_i}
\newcommand{\thetamode}{\theta_m(s,\theta)}
\newcommand{\crossradius}{\rho}
\newcommand{\maxcrossradius}{r_f}
\newcommand{\epsslend}{\epsilon}

\newcommand{\sdum}{\tilde{s}}

\newcommand{\bvRo}{\bv{R}_0}

\newcommand{\activity}{\mathcal{A}}
\newcommand{\modactiv}{\hat{\mathcal{A}}}
\newcommand{\Damkohler}{\mathrm{Da}}

\newcommand{\zerothorder}[1]{{#1}^{(0)}}
\newcommand{\firstorder}[1]{{#1}^{(1)}}

\newcommand{\curlyB}{\mathcal{B}}

\newcommand{\curlyF}{\mathcal{F}}

\newcommand{\curlyI}{\mathcal{I}}
\newcommand{\curlyK}{\mathcal{K}}
\newcommand{\curlyL}{\mathcal{L}}
\newcommand{\curlyO}{\mathcal{O}}
\newcommand{\curlyQ}{\mathcal{Q}}
\newcommand{\curlyW}{\mathcal{W}}

\title{
Slender Diffusion Theory for Reactive Fibres II:
Kinetic Regimes and Analytical Reductions
\thanks{PK and CM  acknowledge funding from the Research and Innovation Foundation of the Republic of Cyprus under Contract No. EXCELLENCE/0524/0363 for the Excellence Hub project “MICROFIBRES”, awarded to PK.}
}

\author{
Christos Marangos\textsuperscript{1},
Lyndon Koens\textsuperscript{2},
Thomas Montenegro-Johnson\textsuperscript{3},
Panayiota Katsamba\textsuperscript{4}
\\[1em]
\small \textsuperscript{1}Computation-based Science and Technology Research Center,\\
\small The Cyprus Institute, Aglantzia 2121, Nicosia, Cyprus.
\\[0.5em]
\small \textsuperscript{2}School of Mathematical Sciences,\\
\small Adelaide University, Adelaide 5005, Australia.
\\[0.5em]
\small \textsuperscript{3}Mathematics Institute, University of Warwick,\\
\small Coventry CV4 7EZ, United Kingdom.
\\[0.5em]
\small \textsuperscript{4}Department of Chemical Engineering,\\
\small Cyprus University of Technology, PO Box 50329,\\
\small 3603 Limassol, Cyprus.\\
\small \texttt{panayiota.katsamba@cut.ac.cy}
}

\date{}

\begin{document}
\maketitle

\begin{abstract}
Systems involving diffusion-controlled reactions on slender fibres are ubiquitous. The possible fibre configurations and types of reaction kinetics produce a significant range of potential behaviours. Unlike a sphere, whose exterior diffusion problem is governed by a single geometric scale, a fibre has a small cross-sectional radius and a much larger length. These scales couple the local, potentially complex concentration-dependent surface kinetics to the long-ranged diffusion field from the entire centreline. Thus, surface reaction kinetics do not merely rescale diffusion around a slender fibre, but can change the asymptotic structure of the surface concentration itself. As the kinetic parameters cannot be interpreted in isolation, but rather relative to slenderness, their feedback may alter the leading concentration field or enter only as a correction. Building on the general slender diffusion theory developed in Part~I (Marangos \textit{et al.} 2026), we determine how linear and saturating reaction laws select distinct reduced models and derive analytical reference solutions for canonical fibre geometries.

For
linear reaction kinetics, the finite-reaction and
weak-reaction regimes are distinguished. The resultant equations are used to determine semi-analytical solutions
for straight fibres, arc-rods and tori. For a saturating
Michaelis-Menten-type law, four distinguished regimes are identified relating to
nonlinear feedback, the unsaturated limit, or a saturated flux. The different regimes recover the prescribed surface
activity and linear reaction kinetics in their appropriate limits.
Comparisons with full SDT and boundary-element solutions validate the asymptotic approach and quantify how reaction law and centreline geometry jointly
control concentration. The results reduce a three-dimensional nonlinear
diffusion problem to a one-dimensional integral equations and a system of algebraic equations, providing efficient reference models for 
reactive slender bodies.
\end{abstract}



\section{Introduction}
\label{introduction}
Diffusion-controlled surface reactions on slender fibres arise in catalytic and phoretic filaments, biological uptake structures, reactive microelectrodes and dissolving or chemically transforming fibres. In each case the diffusion outside the body is coupled to a local surface law. Yet a slender fibre is not simply a sphere stretched in one direction. Whereas a sphere is characterised by one geometric scale, a fibre possesses a small cross-sectional radius \(r_f\) and a much larger length \(l\). The slenderness of the fibre is defined as \(\epsilon=r_f/l\ll 1\). This separation of scales fundamentally changes the relation between reaction and diffusion. Surface kinetics act locally, but the concentration on which they depend is generated by fluxes distributed along the entire centreline. Consequently, the concentration at one point on a fibre may be altered by distant portions of the same body, by its ends, and by curvature or close approach of arclength-separated segments.

This long-ranged coupling means that surface reaction kinetics do not merely rescale the concentration field around a slender fibre. They can alter its asymptotic structure. A kinetic parameter that would be interpreted directly for a sphere must instead be considered relative to the slenderness of the fibre. Depending on its scaling with \(\epsilon\), reaction feedback may enter the leading-order concentration problem, modify only the first algebraic correction, or lie beyond the accuracy retained by the reduced theory. The distinction is particularly important because the surface concentration of a slender body carries logarithmic dependence on \(\epsilon\). Thus, a reaction contribution that appears weak when considered independently can nevertheless affect a retained asymptotic order, while a finite local kinetic coefficient need not influence the leading concentration field. 

The parameter space becomes still richer for nonlinear or saturating surface reactions. For linear reaction kinetics, the Damk\"ohler number \(Da\) compares the interfacial kinetic rate with diffusion. For a saturating reaction law, a second parameter \(\Lambda\) sets the limiting turnover flux relative to the prescribed activity scale. Neither parameter alone determines the appropriate reduced model. Instead, the relevant balance is selected jointly by \(Da\), \(\Lambda\), and \(\epsilon\), together with the nonlocal geometry of the centreline. The same physical reaction law can therefore produce qualitatively distinct reduced descriptions: one in which the concentration-dependent flux must be determined self-consistently at leading order, another in which it first appears as a perturbation to prescribed surface activity, or a saturated limit in which the concentration-dependent contribution becomes effectively constant at the retained order.

Slender-body theory provides a natural framework for resolving these
effects without repeatedly solving a fully three-dimensional exterior
diffusion problem.  In phoretic settings, reduced descriptions have
progressed from straight active particles \cite{yariv08, schnitzer15, ibrahim18, yariv20} to arbitrary three-dimensional
centrelines, chemical patterning, loops and knots
\cite{katsamba20,katsamba22,katsamba24a, katsamba24b}. Yet, curved fibres with concentration-dependent reaction kinetics necessitated a generalised theory to determine how  geometric non-locality and local
reaction feedback couple to determine the concentration field.

Part~I of this work  supplied that theory \cite{marangos26a}, by generalising the asymptotic framework for slender diffusive fibres of arbitrary 3D centreline \cite{katsamba20} to accommodate concentration-dependent flux laws and arbitrary azimuthal variations. The resulting generalised slender diffusion theory (SDT) for reactive fibres reduces the exterior Laplace problem to an integral
equation over the body's centreline and a set of algebraic relations for the angular Fourier modes. Both the leading and first algebraic orders in slenderness were retained in this formulation.  Part~I therefore provides the generalised reaction-diffusion framework and its
numerical implementation. The purpose of the present, Part ~II paper, is to specialise to linear and saturating reaction kinetics, extract the distinct kinetic regimes and derive reduced models and canonical reference solutions that arise depending on how the reaction kinetic parameters (the Damk\"ohler number and the saturation parameter $\Lambda$) scale with the slenderness $\epsilon$.   Motivated in part by degrading and leaching  microplastic fibres, we  considered finite and weak reaction scalings, in which kinetic feedback enters respectively at leading and first algebraic order.

We first consider linear reaction kinetics, distinguishing the regime in which reaction feedback modifies the leading concentration from the weak-reaction limit, in which it first enters as a correction to prescribed surface activity. Analytical and semi-analytical reductions for straight fibres, circular arc-rods and uniformly active tori then expose the joint effects of kinetic strength and centreline geometry. We next examine a saturating Michaelis-Menten-type reaction law. The relative scalings of the Damk\"ohler number and saturation parameter with slenderness select four distinguished regimes, spanning nonlinear leading-order feedback, weak unsaturated and saturated corrections, and a saturated-flux limit. These reductions establish the connections between saturating and linear kinetics, and with prescribed surface activity. The reduced models are tested against the general SDT formulation and, for saturating kinetics, boundary-element calculations. Together, they turn the general framework of Part~I into a practical hierarchy of kinetic models, identifying how reaction law and fibre geometry jointly determine the surface concentration.

The paper is organised as follows. Section~2 recalls the formulation and modal equations required from Part~I. Sections~3 and~4 develop the linear and saturating kinetic reductions, respectively. Section~5 presents validation and numerical results, and Section~6 discusses the implications and scope of the theory.

\section{Problem formulation and general SDT equations}\label{problem_description}
We use the generalised slender diffusion theory derived in \cite{marangos26a}. Here, we collect the problem formulation, notation and modal equations required to examine different reaction laws and parameter scalings. The asymptotic derivation and convergence of the centreline integral operators are given in \cite{marangos26a}.

\subsection{Geometry, diffusion problem and nondimensionalisation}\label{model}
We consider a chemically active filament of half-length $l$ and maximal cross-sectional radius $\maxcrossradius$, with slenderness $\epsslend=\maxcrossradius/l\ll1$. The filament occupies a bounded region $V_f$ with surface $S_f$, and the surrounding fluid occupies $\Omega=\mathbb{R}^3\setminus V_f$. The unit normal $\no$ points out of the filament and into the fluid. We scale lengths by $l$, the surface flux by a prescribed positive scale $[\modactiv]$, and the concentration by $[c]=\maxcrossradius[\modactiv]/D$, where $D$ is the constant solute diffusivity. All variables below are dimensionless.

The surface is parametrised by the centreline arclength $s$ and azimuthal angle $\theta$ as
\begin{gather}
\surf(s,\theta)=\rc(s)+\epsslend\crossradius(s)\erho(s,\theta), \quad -1\leq s\leq1, \quad -\pi<\theta\leq\pi, \nonumber \\
\erho(s,\theta)=\cos\thetamode\,\norhat(s)+\sin\thetamode\,\binorhat(s), \quad
\thetamode=\theta-\thetators(s), \quad \thetators'(s)=\torsion(s).
\label{surface_parametrisation_dimensionless}
\end{gather}
Here, $|\rc'(s)|=1$, $\rc'=\tanhat$, $0\leq\crossradius(s)\leq1$ is the radius profile, and $\{\tanhat,\norhat,\binorhat\}$ is the Serret--Frenet frame with curvature $\curvature$ and torsion $\torsion$. For a straight filament, the normal and binormal are chosen as fixed orthogonal vectors perpendicular to the tangent. We assume a smooth, non-self-intersecting centreline, with the local cross-sectional radius small compared with the radius of curvature and distinct filament portions separated by distances large compared with the thickness.

Solute transport is assumed to be steady and dominated by diffusion, with negligible advection and no bulk sources or reactions. The same formulation applies in a quasi-steady setting when diffusion equilibrates sufficiently rapidly compared with changes in geometry or surface chemistry. The dimensionless concentration satisfies
\begin{gather}
\nabla^2 c=0 \quad \text{in }\Omega, \quad c(\x)\to0 \quad \text{as }|\x|\to\infty, \nonumber \\
-\epsslend\,\no\cdot\nabla c=\modactiv(c,s,\theta) \quad \text{on }S_f.
\label{dimensionless_diffusion_problem}
\end{gather}
The surface flux $\modactiv(c,s,\theta)$ is evaluated at the local concentration $c(s,\theta)$, with positive and negative values corresponding to release and absorption, respectively. If the ambient concentration is nonzero, $c$ denotes the disturbance from that background and the reaction law incorporates the corresponding concentration shift.

\subsection{General Fourier modal equations}\label{solution_fourier_modes}
The surface concentration and activity are expanded consistently in the slenderness parameter,
\begin{gather}
c(s,\theta)=\zerothorder{c}(s,\theta)+\epsslend\firstorder{c}(s,\theta)+\curlyO(\epsslend^2), \nonumber \\
\modactiv(c,s,\theta)=\zerothorder{\modactiv}(c,s,\theta)+\epsslend\firstorder{\modactiv}(c,s,\theta)+\curlyO(\epsslend^2).
\label{c_A_eps_expansion}
\end{gather}
The superscripts denote algebraic orders, whose coefficients may retain logarithmic dependence on $\epsslend$. The expansions are assumed to remain ordered in the regime considered. The activity coefficients follow by substituting the concentration expansion and the assumed kinetic parameter scalings into the reaction law. Their argument $c$ denotes dependence on $\zerothorder{c}$ at leading order and, in general, on both $\zerothorder{c}$ and $\firstorder{c}$ at first order.

At each algebraic order $k=0,1$, the angular dependence is resolved into Fourier modes in the torsion-corrected angle $\thetamode$,
\begin{gather}
2\pi\crossradius(s)\modactiv^{(k)}(c,s,\theta)=\modactiv^{(k)}_0(c,s)
+\sum_{n=1}^{\infty}\Big[\modactiv^{(k)}_{c,n}(c,s)\cos\big(n\theta_m(s,\theta)\big)+\modactiv^{(k)}_{s,n}(c,s)\sin\big(n\theta_m(s,\theta)\big)\Big], \nonumber \\
2\pi c^{(k)}(s,\theta)=c^{(k)}_0(s)+\sum_{n=1}^{\infty}\Big[c^{(k)}_{c,n}(s)\cos\big(n\theta_m(s,\theta)\big)+c^{(k)}_{s,n}(s)\sin\big(n\theta_m(s,\theta)\big)\Big].
\label{fourier_decomp_lead_next}
\end{gather}
The subscripts $c,n$ and $s,n$ denote cosine and sine modes, respectively. The activity modes include the radius profile $\crossradius(s)$ in their definition.

We introduce the centreline separation vector and local logarithmic factor
\begin{gather}
\bvRo(s,\sdum)=\rc(s)-\rc(\sdum), \quad L(s)=\ln\left(\frac{4(1-s^2)}{\epsslend^2\crossradius^2(s)}\right).
\label{centreline_separation_and_logarithm}
\end{gather}
Using the integral operators defined below, the leading-order modal equations derived in \cite{marangos26a} are
\begin{gather}
2\zerothorder{c}_0(s)=\zerothorder{\modactiv}_0(c,s)L(s)+\curlyI_1\big(\zerothorder{\modactiv}_0,s\big), \nonumber \\
\zerothorder{c}_{c,n}(s)=\frac{1}{n}\zerothorder{\modactiv}_{c,n}(c,s), \quad \zerothorder{c}_{s,n}(s)=\frac{1}{n}\zerothorder{\modactiv}_{s,n}(c,s), \quad n\geq1.
\label{c_lead_fourier_modes}
\end{gather}
At next order, the modal equations are
\begin{gather}
2\firstorder{c}_0(s)=\firstorder{\modactiv}_0(c,s)L(s)+\curlyI_1\big(\firstorder{\modactiv}_0,s\big)-\frac{1}{2}\crossradius(s)\curvature(s)\zerothorder{\modactiv}_{c,1}(c,s) 
-\curlyI_2\big(\crossradius\zerothorder{\modactiv}_{c,1},s\big)+\curlyI_3\big(\crossradius\zerothorder{\modactiv}_{s,1},s\big), \nonumber \\
\firstorder{c}_{c,1}(s)=\firstorder{\modactiv}_{c,1}(c,s)+\frac{1}{2}\crossradius(s)\curvature(s)\big[L(s)-3\big]\zerothorder{\modactiv}_0(c,s)-\crossradius(s)\curlyI_4\big(\zerothorder{\modactiv}_0,s\big), \nonumber \\
\firstorder{c}_{c,n}(s)=\frac{1}{n}\firstorder{\modactiv}_{c,n}(c,s)+\frac{1}{2n(n-1)}\crossradius(s)\curvature(s)\zerothorder{\modactiv}_{c,n-1}(c,s), \quad n\geq2, \nonumber \\
\firstorder{c}_{s,1}(s)=\firstorder{\modactiv}_{s,1}(c,s)-\crossradius(s)\curlyI_5\big(\zerothorder{\modactiv}_0,s\big), \nonumber \\
\firstorder{c}_{s,n}(s)=\frac{1}{n}\firstorder{\modactiv}_{s,n}(c,s)+\frac{1}{2n(n-1)}\crossradius(s)\curvature(s)\zerothorder{\modactiv}_{s,n-1}(c,s), \quad n\geq2.
\label{c_next_fourier_modes}
\end{gather}
Here, the centreline integral operators act on a scalar function $f$ of arclength and are defined by
\begin{gather}
\curlyI_1(f,s)=\int_{-1}^{1}\left[\frac{f(\sdum)}{|\bvRo(s,\sdum)|}-\frac{f(s)}{|\sdum-s|}\right]\dd\sdum, \nonumber \\
\curlyI_2(f,s)=\int_{-1}^{1}\left[\frac{\curvature(\sdum)}{2|\bvRo(s,\sdum)|}-\frac{\bvRo(s,\sdum)\cdot\norhat(\sdum)}{|\bvRo(s,\sdum)|^3}\right]f(\sdum)\dd\sdum, \quad
\curlyI_3(f,s)=\int_{-1}^{1}\frac{\bvRo(s,\sdum)\cdot\binorhat(\sdum)}{|\bvRo(s,\sdum)|^3}f(\sdum)\dd\sdum, \nonumber \\
\curlyI_4(f,s)=\int_{-1}^{1}\left[\frac{\bvRo(s,\sdum)\cdot\norhat(s)}{|\bvRo(s,\sdum)|^3}f(\sdum)+\frac{\curvature(s)f(s)}{2|\sdum-s|}\right]\dd\sdum, \quad
\curlyI_5(f,s)=\int_{-1}^{1}\frac{\bvRo(s,\sdum)\cdot\binorhat(s)}{|\bvRo(s,\sdum)|^3}f(\sdum)\dd\sdum.
\label{integral_operators}
\end{gather}
The operator $\curlyI_1$ describes nonlocal interactions along the centreline. The operators $\curlyI_2$ and $\curlyI_4$ describe curvature couplings through normal projections, while $\curlyI_3$ and $\curlyI_5$ describe binormal couplings associated with torsion and vanish for planar centrelines. The normal projections in $\curlyI_2$ and $\curlyI_4$ use the source and observation normals, respectively, and have opposite leading local signs.

The subtraction terms in Eq.~\eqref{integral_operators} are combined inside the integrands before integration. The regularity conditions and endpoint treatment are given in Appendix~B of \cite{marangos26a}. These conditions permit piecewise-smooth arguments, with evaluation points for $\curlyI_1$ and $\curlyI_4$ excluded from jumps in their arguments. Convergence of the operators does not imply uniform validity of the concentration approximation across activity interfaces or near filament tips.

The modal relations in Eqs.~\eqref{c_lead_fourier_modes} and \eqref{c_next_fourier_modes} apply to each reaction law considered below once its leading and next-order activity coefficients have been identified. The concentration fields are reconstructed using Eq.~\eqref{fourier_decomp_lead_next} and combined according to Eq.~\eqref{c_A_eps_expansion}.

\subsection{Prescribed surface activity as a reference solution}\label{PSA}
For prescribed surface activity (PSA), the surface flux is independent of the concentration and satisfies $\modactiv(c,s,\theta)=\activity(s,\theta)$. The prescribed activity may vary with both arclength and azimuthal angle and is held fixed in the slenderness expansion. Consequently, $\zerothorder{\modactiv}(c,s,\theta)=\activity(s,\theta)$ and $\firstorder{\modactiv}(c,s,\theta)=0$. We denote its profile-weighted Fourier modes by $\activity_0$, $\activity_{c,n}$ and $\activity_{s,n}$, following Eq.~\eqref{fourier_decomp_lead_next}.

The leading-order concentration modes follow from Eq.~\eqref{c_lead_fourier_modes},
\begin{gather}
2\zerothorder{c}_0(s)=\activity_0(s)L(s)+\curlyI_1\big(\activity_0,s\big), \nonumber \\
\zerothorder{c}_{c,n}(s)=\frac{1}{n}\activity_{c,n}(s), \quad \zerothorder{c}_{s,n}(s)=\frac{1}{n}\activity_{s,n}(s), \quad n\geq1.
\label{c_lead_modes_PSA}
\end{gather}
Since the activity has no first-order correction, the next-order concentration follows entirely from the geometric contributions in Eq.~\eqref{c_next_fourier_modes}. The Fourier modes satisfy
\begin{gather}
2\firstorder{c}_0(s)=-\frac{1}{2}\crossradius(s)\curvature(s)\activity_{c,1}(s)-\curlyI_2\big(\crossradius\activity_{c,1},s\big)+\curlyI_3\big(\crossradius\activity_{s,1},s\big), \nonumber \\
\firstorder{c}_{c,1}(s)=\frac{1}{2}\crossradius(s)\curvature(s)\big[L(s)-3\big]\activity_0(s)-\crossradius(s)\curlyI_4\big(\activity_0,s\big), \nonumber \\
\firstorder{c}_{c,n}(s)=\frac{1}{2n(n-1)}\crossradius(s)\curvature(s)\activity_{c,n-1}(s), \quad n\geq2, \nonumber \\
\firstorder{c}_{s,1}(s)=-\crossradius(s)\curlyI_5\big(\activity_0,s\big), \quad \firstorder{c}_{s,n}(s)=\frac{1}{2n(n-1)}\crossradius(s)\curvature(s)\activity_{s,n-1}(s), \quad n\geq2.
\label{c_next_PSA}
\end{gather}
These expressions, derived in \cite{marangos26a}, are restated here to initialise the iterative LRK and SRK calculations and provide a reference for their limiting cases. They also supply the leading-order concentration in regimes where the reaction-dependent contribution first enters at the next algebraic order.

\subsection{Overview of kinetic regimes}\label{kinetic_regimes}

The kinetic regimes considered in this work are distinguished by the
scalings of the reaction parameters relative to the slenderness
$\epsslend$, and are summarised in Table~\ref{tab:kinetic_regimes}.
Here, PSA denotes the prescribed-surface-activity reference problem.
For saturating reaction kinetics, the subscripts in $\mathrm{SRK}_{ij}$
indicate $\Damkohler=\curlyO(\epsslend^i)$ and
$\Lambda=\curlyO(\epsslend^j)$, where $\Lambda$ is the saturation
parameter.  Motivated in part by degrading and leaching microplastic
fibres, we focus on regimes in which reaction feedback enters at either
leading or first algebraic order.

\begin{table}[t]
\centering
\caption{Summary of the prescribed-surface-activity reference problem
and the distinguished kinetic regimes considered in this work. For
saturating reaction kinetics, $\mathrm{SRK}_{ij}$ denotes
$\Damkohler=\curlyO(\epsslend^i)$ and
$\Lambda=\curlyO(\epsslend^j)$.}
\label{tab:kinetic_regimes}
\small
\renewcommand{\arraystretch}{1.2}
\begin{tabular}{p{0.14\linewidth}p{0.13\linewidth}
                p{0.25\linewidth}p{0.37\linewidth}}
\hline
Reaction law & Regime & Parameter scaling &
Reduced behaviour through $\curlyO(\epsslend)$ \\
\hline
Reference
& PSA
& $\modactiv=\activity$
& Prescribed surface activity; no concentration-dependent reaction
feedback enters at either retained order. \\
\hline
Linear
& $\mathrm{LRK0}$
& $\Damkohler=\curlyO(\epsslend^0)$
& Linear reaction feedback enters the leading-order problem and is
determined self-consistently with the nonlocal diffusion operator. \\

Linear
& $\mathrm{LRK1}$
& $\Damkohler=\curlyO(\epsslend)$
& The leading problem is PSA; linear reaction feedback first enters the
$\curlyO(\epsslend)$ correction. \\
\hline
Saturating
& $\mathrm{SRK00}$
& $\Damkohler=\curlyO(\epsslend^0)$,\newline
  $\Lambda=\curlyO(\epsslend^0)$
& Nonlinear reaction feedback enters at leading order and remains
coupled to the concentration through both retained orders. \\

Saturating
& $\mathrm{SRK10}$
& $\Damkohler=\curlyO(\epsslend)$,\newline
  $\Lambda=\curlyO(\epsslend^0)$
& The leading problem is PSA; the first correction coincides with
$\mathrm{LRK1}$, with saturation entering only at higher order. \\

Saturating
& $\mathrm{SRK11}$
& $\Damkohler=\curlyO(\epsslend)$,\newline
  $\Lambda=\curlyO(\epsslend)$
& The leading problem is PSA; a nonlinear saturating contribution enters
in the first correction. \\

Saturating
& $\mathrm{SRK01}$
& $\Damkohler=\curlyO(\epsslend^0)$,\newline
  $\Lambda=\curlyO(\epsslend)$
& The leading problem is PSA; saturation produces a constant
first-order activity. \\
\hline
\end{tabular}
\end{table}

Sections~3 and~4 derive the corresponding reductions for linear and
saturating reaction kinetics, respectively.

\section{Linear reaction kinetics and asymptotic regimes}\label{LRK}
For linear reaction kinetics (LRK), the concentration-dependent contribution to the surface flux is linear in the local concentration \cite{henry06}. In dimensional variables, the modified activity is
\begin{gather}
\modactiv(c,\x)=\activity(\x)+\curlyK c(\x),
\label{modactiv_dimensional_LRK}
\end{gather}
where $\activity$ is the prescribed background activity and $\curlyK$ is a spatially uniform interfacial kinetic coefficient. With the nondimensionalisation introduced in Section~\ref{model}, this becomes
\begin{gather}
\modactiv(c,s,\theta)=\activity(s,\theta)+\Damkohler \, c(s,\theta), \quad \Damkohler=\frac{\curlyK\maxcrossradius}{D}.
\label{modactiv_dimensionless_LRK}
\end{gather}
The Damk\"ohler number compares the strengths of reaction and diffusion. Its scaling with $\epsslend$ determines the algebraic order at which the concentration-dependent activity enters the SDT equations. We first recall the $\Damkohler=\curlyO(\epsslend^0)$ regime developed in \cite{marangos26a}, then derive the weak-reaction regime and establish connections between their solutions.

\subsection{Damk\"ohler number of $\boldsymbol{\curlyO(\epsslend^0)}$}\label{LRK0}
We denote this regime by LRK0, where the zero indicates the scaling $\Damkohler=\curlyO(\epsslend^0)$. The concentration-dependent activity therefore contributes at leading order. Substituting Eq.~\eqref{c_A_eps_expansion} into Eq.~\eqref{modactiv_dimensionless_LRK} gives
\begin{gather}
\zerothorder{\modactiv}(c,s,\theta)=\activity(s,\theta)+\Damkohler\, \zerothorder{c}(s,\theta), \quad \firstorder{\modactiv}(c,s,\theta)=\Damkohler\, \firstorder{c}(s,\theta).
\label{lead_next_modified_activity_LRK0}
\end{gather}
The Fourier normalisation in Eq.~\eqref{fourier_decomp_lead_next} includes the profile in the activity modes, giving $\zerothorder{\modactiv}_0(c,s)=\activity_0(s)+\Damkohler\crossradius(s)\zerothorder{c}_0(s)$. Substitution into Eq.~\eqref{c_lead_fourier_modes} yields the leading-order relations obtained in \cite{marangos26a},
\begin{gather}
\big[2-\Damkohler\, \crossradius(s) L(s)\big]\zerothorder{c}_0 (s) -\Damkohler\, \curlyI_1\big(\crossradius\zerothorder{c}_0,s\big) =\activity_0 (s) L(s)+\curlyI_1(\activity_0,s), \nonumber \\
\zerothorder{c}_{c,n} (s)=\frac{\activity_{c,n} (s)}{n-\Damkohler\,\crossradius(s)}, \quad \zerothorder{c}_{s,n} (s)=\frac{\activity_{s,n} (s)}{n-\Damkohler\,\crossradius(s)}, \quad n\ge1.
\label{c_lead_LRK0}
\end{gather}
Here and below, spatial arguments are suppressed outside the integral operators where this does not cause ambiguity, and $L(s)$ is defined in Eq.~\eqref{centreline_separation_and_logarithm}.

At next order, substitution into Eq.~\eqref{c_next_fourier_modes} gives
\begin{gather}
\big[2-\Damkohler\,\crossradius(s) L(s)\big]\firstorder{c}_0 (s)-\Damkohler\, \curlyI_1\big(\crossradius\firstorder{c}_0,s\big) =-\frac{1}{2}\crossradius(s)\curvature(s) \zerothorder{c}_{c,1} (s) 
-\curlyI_2 \big(\crossradius\zerothorder{c}_{c,1},s\big) +\curlyI_3\big(\crossradius\zerothorder{c}_{s,1},s\big), \nonumber \\
\big[1-\Damkohler\,\crossradius(s)\big]\firstorder{c}_{c,1} (s)=\frac{1}{2}\crossradius(s) \curvature(s)\big(L(s)-3\big)\zerothorder{\modactiv}_0 (c,s)-\crossradius(s) \curlyI_4 \big(\zerothorder{\modactiv}_0,s\big), \nonumber \\
\big[n-\Damkohler\,\crossradius(s)\big] \firstorder{c}_{c,n} (s) =\frac{1}{2}\crossradius(s) \curvature(s) \zerothorder{c}_{c,n-1} (s), \quad n\ge2, \nonumber \\
\big[1-\Damkohler\,\crossradius(s)\big]\firstorder{c}_{s,1} (s)=-\crossradius (s) \curlyI_5\big(\zerothorder{\modactiv}_0,s\big), \nonumber \\
\big[n-\Damkohler\,\crossradius(s)\big]\firstorder{c}_{s,n} (s) =\frac{1}{2}\crossradius(s) \curvature(s) \zerothorder{c}_{s,n-1} (s), \quad n\ge2.
\label{c_next_LRK0}
\end{gather}

The leading and next-order LRK0 relations above were derived in \cite{marangos26a} and are restated here to establish connections with the other reaction regimes. The equations for $\zerothorder{c}_0$ and $\firstorder{c}_0$ contain the same linear integral operator and are solved sequentially by fixed-point iteration initialised from PSA, following the procedure described in Appendix~C of \cite{marangos26a}. Once these modes are known, the remaining angular modes follow directly from the algebraic relations.

The factors $n-\Damkohler\,\crossradius(s)$ must remain nonzero for the angular relations to determine finite mode amplitudes. Since $0\le\crossradius(s)\le1$, the condition $\Damkohler<1$ is sufficient for this angular-mode solvability condition and is compatible with $\Damkohler=\curlyO(\epsslend^0)$. Setting $\Damkohler=0$ recovers the PSA relations in Section~\ref{PSA}.

\subsection{Damk\"ohler number of $\boldsymbol{\curlyO(\epsslend)}$}\label{LRK1}
We denote this regime by LRK1, where the one indicates the scaling $\Damkohler=\curlyO(\epsslend)$. This weak-reaction regime is developed here, extending the LRK0 analysis presented in \cite{marangos26a}. We write
\begin{gather}
\Damkohler=\epsslend\curlyB, \quad \curlyB=\frac{\curlyK l}{D}=\curlyO(\epsslend^0).
\label{LRK1_scaling}
\end{gather}
In this regime, the concentration-dependent activity first contributes to the first algebraic correction. Expanding Eq.~\eqref{modactiv_dimensionless_LRK} consistently gives
\begin{gather}
\zerothorder{\modactiv}(c,s,\theta)=\activity(s,\theta), \quad \firstorder{\modactiv}(c,s,\theta)=\curlyB\zerothorder{c}(s,\theta).
\label{lead_next_modified_activity_LRK1}
\end{gather}
The leading-order concentration therefore coincides with the PSA solution in Eq.~\eqref{c_lead_modes_PSA}. Its logarithmic dependence on $\epsslend$ is retained when evaluating the first-order activity.

Substitution into Eq.~\eqref{c_next_fourier_modes}, followed by elimination of the leading angular concentration modes using Eq.~\eqref{c_lead_modes_PSA}, gives
\begin{gather}
2\firstorder{c}_0 (s)=\curlyB\crossradius(s) \zerothorder{c}_0 (s) L(s) +\curlyB\curlyI_1\big(\crossradius\zerothorder{c}_0,s\big)-\frac{1}{2}\crossradius(s) \curvature(s) \activity_{c,1} (s) \nonumber \\
-\curlyI_2\big(\crossradius\activity_{c,1},s\big)+\curlyI_3\big(\crossradius\activity_{s,1},s\big), \nonumber \\
\firstorder{c}_{c,1} (s) =\curlyB\crossradius(s) \activity_{c,1} (s) +\frac{1}{2}\crossradius(s) \curvature(s) \big(L(s)-3\big)\activity_0 (s)-\crossradius(s) \curlyI_4(\activity_0,s), \nonumber \\
\firstorder{c}_{c,n} (s) =\curlyB \frac{\crossradius(s)\activity_{c,n} (s)}{n^2}+\frac{\crossradius(s) \curvature(s) \activity_{c,n-1} (s)}{2n(n-1)}, \quad n\ge2, \nonumber \\
\firstorder{c}_{s,1} (s)=\curlyB\crossradius(s)\activity_{s,1} (s)-\crossradius (s) \curlyI_5(\activity_0,s), \nonumber \\
\firstorder{c}_{s,n} (s)= \curlyB \frac{\crossradius(s)\activity_{s,n} (s)}{n^2}+\frac{\crossradius(s)\curvature(s)\activity_{s,n-1} (s)}{2n(n-1)}, \quad n\ge2.
\label{c_next_LRK1}
\end{gather}
Every term on the right-hand side is determined by the prescribed activity, geometry and leading PSA solution. The next-order concentration is therefore obtained explicitly, without iteration. Setting $\curlyB=0$ recovers the PSA corrections in Eq.~\eqref{c_next_PSA}. The complete concentration is reconstructed using Eqs.~\eqref{fourier_decomp_lead_next} and \eqref{c_A_eps_expansion}.

\subsection{Analytical LRK solutions and connections between regimes}\label{LRK_analytical_solutions}
We derive reference solutions for straight filaments and uniformly active circular arcs and tori. These geometries simplify the integral operators and allow the two LRK regimes to be compared analytically. The supporting integral identities are collected in Appendix~\ref{appendix_useful_integrals}.


\subsubsection{Straight filaments with $\boldsymbol{\Damkohler=\curlyO(\epsslend^0)}$}\label{LRK0_straight}
For a straight centreline, we obtain $|\bvRo(s,\sdum)|=|\sdum-s|$, the curvature vanishes and $\curlyI_2=\curlyI_3=\curlyI_4=\curlyI_5=0$. We expand the profile-weighted leading concentration and prescribed activity in Legendre polynomials,
\begin{gather}
\crossradius(s)\zerothorder{c}_0(s)=\sum_{m=0}^{\infty}u_mP_m(s), \quad \activity_0(s)=\sum_{m=0}^{\infty}a_mP_m(s).
\label{LRK_straight_legendre_decomposition}
\end{gather}
The coefficients $a_m$ are determined by the prescribed activity, while the unknown coefficients $u_m$ are computed separately for each reaction regime. The reduction uses the eigenvalue identity and orthogonality relation
\begin{gather}
\curlyI_1(P_m,s)=\int_{-1}^{1}\frac{P_m(\sdum)-P_m(s)}{|\sdum-s|}\dd\sdum=-2H_mP_m(s), \quad H_m=\sum_{j=1}^{m}\frac{1}{j}, \quad H_0=0, \nonumber \\
\int_{-1}^{1}P_n(s)P_m(s)\dd s=\frac{2}{2n+1}\delta_{n,m}.
\label{LRK_straight_legendre_identities}
\end{gather}

For LRK0, the concentration-dependent activity enters the leading mean-mode equation. Substituting Eq.~\eqref{LRK_straight_legendre_decomposition} into the mean-mode relation in Eq.~\eqref{c_lead_LRK0}, multiplying by $P_n(s)$ and integrating over $-1<s<1$, we obtain
\begin{gather}
\sum_{m=0}^{\infty}M_{n,m}u_m=\sum_{m=0}^{\infty}N_{n,m}a_m, \quad M_{n,m}=\frac{2n+1}{2}\int_{-1}^{1}\frac{P_n(s)P_m(s)}{\crossradius(s)}\dd s-\Damkohler N_{n,m}, \nonumber \\
N_{n,m}=\frac{2n+1}{4}\int_{-1}^{1}P_n(s)P_m(s)\left(L(s)-2H_m\right)\dd s.
\label{LRK0_straight_system}
\end{gather}
The reaction contribution modifies the matrix $M_{n,m}$ through the term $-\Damkohler N_{n,m}$, while the prescribed forcing matrix is independent of $\Damkohler$.

For a constant radius profile, $\crossradius(s)=1$, the first integral defining $M_{n,m}$ reduces by orthogonality. To evaluate $N_{n,m}$, we use the logarithmic integral identity
\begin{gather}
Q_{n,m}=\int_{-1}^{1}P_n(s)P_m(s)\ln\big(1-s^2\big)\dd s \nonumber \\
=\begin{cases} 0, & n+m\ \text{odd}, \\ -\displaystyle\frac{4}{|n-m|(n+m+1)}, & n+m\ \text{even},\ n\ne m, \\ \displaystyle\frac{4}{2n+1}\Big(\ln2+2H_n-2H_{2n+1}+\frac{1}{2n+1}\Big), & n=m. \end{cases}
\label{ln_Pn_Pm_integral}
\end{gather}
This identity is derived in Appendix~\ref{appendix_log_legendre_integral}. Substituting it into Eq.~\eqref{LRK0_straight_system} gives
\begin{gather}
M_{n,m}^{\text{cyl}}=\delta_{n,m}-\Damkohler N_{n,m}^{\text{cyl}}, \nonumber \\
N_{n,m}^{\text{cyl}}=\begin{cases} 0, & n+m\ \text{odd}, \\ -\displaystyle\frac{2n+1}{|n-m|(n+m+1)}, & n+m\ \text{even},\ n\ne m, \\ \ln\left(\dfrac{4}{\epsslend}\right)+H_n-2H_{2n+1}+\displaystyle\frac{1}{2n+1}, & n=m. \end{cases}
\label{LRK0_straight_cyl_matrices}
\end{gather}
Thus, for the constant radius profile, the Legendre
coefficients satisfy 
\begin{gather}
u_n-\Damkohler\sum_{m=0}^{\infty}N_{n,m}^{\mathrm{cyl}}u_m
=\sum_{m=0}^{\infty}N_{n,m}^{\mathrm{cyl}}a_m,
\quad n\geq0,
\label{LRK0_straight_cyl_reduced_system}
\end{gather}
where all matrix entries are given explicitly in Eq.~\eqref{LRK0_straight_cyl_matrices} and therefore by truncating the expansion it reduces the mean concentration problem to a finite linear system.

For the spheroidal profile $\crossradius(s)=\sqrt{1-s^2}$, the logarithmic factor is independent of $s$. Orthogonality therefore diagonalises the forcing matrix, giving
\begin{gather}
\sum_{m=0}^{\infty}M_{n,m}^{\text{sph}}u_m=\left[\ln\left(\frac{2}{\epsslend}\right)-H_n\right]a_n, \nonumber \\
M_{n,m}^{\text{sph}}=\frac{2n+1}{2}C_{n,m}-\Damkohler\left[\ln\left(\frac{2}{\epsslend}\right)-H_m\right]\delta_{n,m},
\label{LRK0_straight_sph_matrices}
\end{gather}
where the coefficients $C_{n,m}$ are defined as
\begin{gather}
C_{n,m}=\int_{-1}^{1}\frac{P_n(s)P_m(s)}{\sqrt{1-s^2}}\dd s.
\label{LRK0_straight_sph_Cnm}
\end{gather}
The coefficients $C_{n,m}$ can be evaluated using the Gauss--Chebyshev quadrature rule in Eq.~\eqref{gauss_chebyshev_quad_rule_first_kind}, as described in Appendix~\ref{appendix_Cnm_integral}.

The leading angular concentration modes remain the same as   those in Eq.~\eqref{c_lead_LRK0}. The geometric forcing in the next-order equations vanishes for a straight centreline. Consequently, the next-order problem is homogeneous, and the branch continued from the PSA solution has $\firstorder{c}=0$.

\subsubsection{Straight filaments with $\boldsymbol{\Damkohler=\curlyO(\epsslend)}$}\label{LRK1_straight}
For LRK1 i.e., $\Damkohler=\epsslend\curlyB$ with $\curlyB=\curlyO(\epsslend^0)$, the leading concentration satisfies the PSA relations in Eq.~\eqref{c_lead_modes_PSA}. Substituting the expansion in Eq.~\eqref{LRK_straight_legendre_decomposition} into its mean-mode equation and applying the same Legendre projection gives
\begin{gather}
\sum_{m=0}^{\infty}M_{n,m}u_m=\sum_{m=0}^{\infty}N_{n,m}a_m, \quad M_{n,m}=\frac{2n+1}{2}\int_{-1}^{1}\frac{P_n(s)P_m(s)}{\crossradius(s)}\dd s, \nonumber \\
N_{n,m}=\frac{2n+1}{4}\int_{-1}^{1}P_n(s)P_m(s)\left(L(s)-2H_m\right)\dd s.
\label{LRK1_straight_system}
\end{gather}
The leading angular modes remain those in Eq.~\eqref{c_lead_modes_PSA}. The reaction contribution first enters at next order through Eq.~\eqref{c_next_LRK1}. Using Eq.~\eqref{LRK_straight_legendre_decomposition} and the eigenvalue identity in Eq.~\eqref{LRK_straight_legendre_identities}, we obtain
\begin{gather}
2\firstorder{c}_0(s)=\curlyB\sum_{m=0}^{\infty}u_m\left(L(s)-2H_m\right)P_m(s), \nonumber \\
\firstorder{c}_{c,n}(s)=\curlyB\frac{\crossradius(s)\activity_{c,n}(s)}{n^2}, \quad \firstorder{c}_{s,n}(s)=\curlyB\frac{\crossradius(s)\activity_{s,n}(s)}{n^2}.
\label{LRK1_straight_correction}
\end{gather}

For the constant radius profile, $\crossradius(s)=1$, orthogonality gives
\begin{gather}
M_{n,m}^{\text{cyl}}=\delta_{n,m},
\label{LRK1_straight_cyl_matrices}
\end{gather}
while $N_{n,m}^{\text{cyl}}$ is given in Eq.~\eqref{LRK0_straight_cyl_matrices}. For the spheroidal profile, the corresponding system reduces to
\begin{gather}
\sum_{m=0}^{\infty}M_{n,m}^{\text{sph}}u_m=\left[\ln\left(\frac{2}{\epsslend}\right)-H_n\right]a_n, \quad M_{n,m}^{\text{sph}}=\frac{2n+1}{2}C_{n,m}.
\label{LRK1_straight_sph_matrices}
\end{gather}
The coefficients $C_{n,m}$ are defined in Eq.~\eqref{LRK0_straight_sph_Cnm}. In either regime, truncating the Legendre expansions at degree $T$ gives a finite linear system with $0\le n,\,m\le T$.

Fig.~\ref{fig:lrk_str_reductions} compares the LRK0 and
LRK1 straight-filament predictions for the same geometry, background
activity and Damk\"ohler number. This comparison illustrates the
difference between retaining reaction feedback in the leading
problem and treating it as a first correction to the PSA solution.

\subsubsection{Uniformly active arc-rods with $\boldsymbol{\Damkohler=\curlyO(\epsslend^0)}$}\label{LRK0_arc_rod}
We consider a circular-arc rod with cylindrical endcaps, whose centreline is parametrised by
\begin{gather}
\rc_{\mathrm{arc}}(s)=\big(R\cos(s/R)-R,R\sin(s/R),0\big), \quad -1\le s\le1.
\label{LRK_r_circular_arc}
\end{gather}
Since $|\rc_{\mathrm{arc}}'(s)|=1$, the parameter $s$ is arclength and the total centreline length is 2. We take $R>1/\pi$ and impose the geometric separation assumptions stated in Section~\ref{model}. The Serret--Frenet quantities and centreline projections reduce to
\begin{gather}
\norhat(s)=-\big(\cos(s/R),\sin(s/R),0\big), \quad \curvature(s)=\frac{1}{R}, \quad
|\bvRo|=2R\sin\left(\frac{|\sdum-s|}{2R}\right), \nonumber \\ \bvRo\cdot\binorhat(s)=\bvRo\cdot\binorhat(\sdum)=0, \quad
\bvRo\cdot\norhat(\sdum)=2R\sin^2\left(\frac{\sdum-s}{2R}\right)=-\bvRo\cdot\norhat(s).
\label{LRK_circular_arc_geometry}
\end{gather}
Substitution into Eq.~\eqref{integral_operators} gives, for any admissible argument $f$,
\begin{gather}
\curlyI_2(f,s)=\curlyI_3(f,s)=\curlyI_5(f,s)=0, \quad \curlyI_4(f,s)=-\frac{1}{2R}\curlyI_1(f,s).
\label{LRK_circular_arc_operators}
\end{gather}

The cylindrical profile and uniform background activity satisfy $\crossradius=\activity=1$, giving $\activity_0=2\pi$ and $\activity_{c,n}=\activity_{s,n}=0$ for $n\ge1$.  Substituting these activity modes and Eq.~\eqref{LRK_circular_arc_operators} into Eqs.~\eqref{c_lead_LRK0} and \eqref{c_next_LRK0}, and evaluating the constant-argument integral as detailed below, yields
\begin{gather}
\left[2-\Damkohler\ln\left(\frac{4(1-s^2)}{\epsslend^2}\right)\right]\zerothorder{c}_0(s)-\Damkohler\curlyI_1\big(\zerothorder{c}_0,s\big) 
=2\pi\ln\left[\frac{64R^2}{\epsslend^2}\frac{\cos(s/2R)-\cos(1/2R)}{\cos(s/2R)+\cos(1/2R)}\right], \nonumber \\
\firstorder{c}_{c,1}(s)=\frac{(2-3\Damkohler)\zerothorder{c}_0(s)-6\pi}{2R(1-\Damkohler)}.
\label{LRK0_arc}
\end{gather}

The explicit forcing in the first relation follows from the constant-argument identity 
\begin{gather}
\curlyI_1(1,s)=\int_{-1}^{1}\left(\frac{1}{2R\sin\big(|\sdum-s|/2R\big)}-\frac{1}{|\sdum-s|}\right)\dd\sdum 
=\ln\left[\frac{16R^2}{1-s^2}\frac{\cos(s/2R)-\cos(1/2R)}{\cos(s/2R)+\cos(1/2R)}\right].
\label{LRK_I1_circular_arc}
\end{gather}
This follows by splitting the integral at $\sdum=s$ and integrating the cosecant and subtraction terms together on each side. Combining the endpoint contributions gives a product of tangent functions, which simplifies to the cosine ratio in Eq.~\eqref{LRK_I1_circular_arc}.

To obtain the second relation in Eq.~\eqref{LRK0_arc}, we use $\curlyI_4=-\curlyI_1/2R$ in the first cosine equation of Eq.~\eqref{c_next_LRK0}. We then eliminate the integral involving the leading concentration using the first relation in Eq.~\eqref{LRK0_arc}, leaving an algebraic expression for the first cosine correction in terms of the leading mean.

All leading angular modes vanish. The next-order mean equation is homogeneous, and the branch continued from PSA has $\firstorder{c}_0=0$. The next-order sine modes and cosine modes with $n\ge2$ also vanish. Thus, only the leading mean requires the solution of an implicit integral equation, after which the first cosine correction follows directly from Eq.~\eqref{LRK0_arc}. The surface concentration is reconstructed using Eqs.~\eqref{fourier_decomp_lead_next} and \eqref{c_A_eps_expansion}.

Setting $\Damkohler=0$ in Eq.~\eqref{LRK0_arc} and reconstructing the concentration recovers the leading-order and next-order solutions for a uniformly active circular arc in Eqs.~(43)--(44) of \cite{katsamba22}, with their half-angle parameter related to the present radius by $\alpha=1/R$.

\subsubsection{Uniformly active arc-rods with $\boldsymbol{\Damkohler=\curlyO(\epsslend)}$}\label{LRK1_arc_rod}
We retain the circular-arc geometry, cylindrical profile and uniform background activity of Section~\ref{LRK0_arc_rod}, but now take $\Damkohler=\epsslend\curlyB$, with $\curlyB=\curlyO(\epsslend^0)$. The leading concentration satisfies the PSA relations in Eq.~\eqref{c_lead_modes_PSA}, whose mean is obtained explicitly using Eq.~\eqref{LRK_I1_circular_arc}.

At next order, Eq.~\eqref{c_next_LRK1} gives the reaction contribution to the mean. Using $\curlyI_4=-\curlyI_1/2R$, the first cosine correction also follows explicitly and retains its PSA value. The resulting nonzero modes are
\begin{gather}
\zerothorder{c}_0(s)=\pi\ln\left[\frac{64R^2}{\epsslend^2}\frac{\cos(s/2R)-\cos(1/2R)}{\cos(s/2R)+\cos(1/2R)}\right], \nonumber \\
2\firstorder{c}_0(s)=\curlyB\left[\zerothorder{c}_0(s)\ln\left(\frac{4(1-s^2)}{\epsslend^2}\right)+\curlyI_1\big(\zerothorder{c}_0,s\big)\right], \nonumber \\
\firstorder{c}_{c,1}(s)=\frac{\pi}{R}\left(\ln\left[\frac{64R^2}{\epsslend^2}\frac{\cos(s/2R)-\cos(1/2R)}{\cos(s/2R)+\cos(1/2R)}\right]-3\right).
\label{LRK1_arc}
\end{gather}
All leading angular modes vanish, together with the next-order sine modes and cosine modes with $n\ge2$. The next-order mean requires only the evaluation of $\curlyI_1$ acting on the known leading concentration, so no implicit equation remains. In this regime, reaction modifies the mean concentration at the first algebraic correction, while the first cosine mode retains its PSA value.

Setting $\curlyB=0$ in Eq.~\eqref{LRK1_arc} recovers the PSA solution derived in \cite{katsamba22}. Moreover, substituting $\Damkohler=\epsslend\curlyB$ into Eq.~\eqref{LRK0_arc} and consistently re-expanding the concentration recovers Eq.~\eqref{LRK1_arc} through the first algebraic order.

\subsubsection{Uniformly active torus with $\boldsymbol{\Damkohler=\curlyO(\epsslend^0)}$}\label{LRK0_torus}
The limit $R\to1/\pi$ closes the circular centreline in Eq.~\eqref{LRK_r_circular_arc}, with $s=-1$ and $s=1$ identified. We retain the constant profile and uniform background activity, $\crossradius=\activity=1$, while the curvature becomes $\curvature=\pi$ and the torsion remains zero. Also, the open-filament expansion is not uniform as the ends join. Since the leading mean remains unknown inside the integral equation, we determine it using a formulation that respects the periodic geometry.

Following the closed-loop formulation of \cite{katsamba24a}, we introduce a periodic arclength offset $q\in[-1,1]$, with $s+q$ understood modulo the total centreline length 2. The integration interval is centred at the observation point, and the endpoint-dependent local logarithm is replaced by $2\ln(2/\epsslend)$. The leading mean-mode equation becomes
\begin{gather}
2\left[1-\Damkohler\ln\left(\frac{2}{\epsslend}\right)\right]\zerothorder{c}_0(s) -\Damkohler \int_{-1}^{1}\left[\frac{\zerothorder{c}_0(s+q)}{|\bvRo(s,s+q)|}-\frac{\zerothorder{c}_0(s)}{|q|}\right]\dd q=4\pi\lambda_{\epsslend},
\label{LRK0_torus_periodic_mean}
\end{gather}
where the factor $\lambda_\epsslend$ is defined as
\begin{gather}
\lambda_{\epsslend} = \ln\left(\frac{8}{\epsslend\pi} \right).
\label{lambda_eps_definition}
\end{gather}
To resolve the dependence around the centreline, we expand the mean concentration in complex Fourier modes and use the circular separation,
\begin{gather}
\zerothorder{c}_0(s)=\sum_{n=-\infty}^{\infty}\hat{c}_n e^{in\pi s}, \quad |\bvRo(s,s+q)|=\frac{2}{\pi}\sin\left(\frac{\pi|q|}{2}\right).
\label{LRK0_torus_centreline_fourier}
\end{gather}
Here, the index $n$ describes variation around the centreline, independently of the azimuthal Fourier modes. The concentration is real when $\hat{c}_{-n}=\overline{\hat{c}_n}$. Substituting Eq.~\eqref{LRK0_torus_centreline_fourier} into Eq.~\eqref{LRK0_torus_periodic_mean}, multiplying by $e^{-im\pi s}$ and integrating over one period gives
\begin{gather}
\hat{c}_n\left\{2\left[1-\Damkohler\ln\left(\frac{2}{\epsslend}\right)\right]-\Damkohler\mu_n\right\}=4\pi\lambda_{\epsslend}\delta_{n,0}, \quad
\mu_n=\int_{-1}^{1} \left(\frac{\pi e^{in\pi q}}{2 \sin\big(\pi|q|/2\big)}-\frac{1}{|q|}\right) \dd q.
\label{LRK0_torus_fourier_coefficients}
\end{gather}
The uniform forcing appears only in the zeroth centreline mode. On the rotationally symmetric branch continued from PSA, the unforced coefficients vanish for $n\ne0$, so the leading mean is independent of $s$. Evaluating the remaining integral gives $\mu_0=2\ln(4/\pi)$, which determines the leading mean from Eq.~\eqref{LRK0_torus_fourier_coefficients}.

The periodic first cosine equation retains the algebraic form of the second relation in Eq.~\eqref{LRK0_arc}, with $R=1/\pi$. Combining this relation with the leading mean gives
\begin{gather}
\zerothorder{c}_0=\frac{2\pi\lambda_{\epsslend}}{1-\Damkohler\lambda_{\epsslend}}, \quad \firstorder{c}_{c,1}=\frac{\pi^2(2\lambda_{\epsslend}-3)}{(1-\Damkohler\lambda_{\epsslend})(1-\Damkohler)}.
\label{LRK0_torus_modes}
\end{gather}
All remaining modes vanish on this branch, including the next-order mean. The concentration is independent of position around the centreline, while curvature produces an azimuthal variation at the first algebraic correction. The displayed denominators must remain nonzero, and the retained contributions must remain asymptotically ordered.

Setting $\Damkohler=0$ recovers the uniformly active toroidal PSA solution of \cite{katsamba24a} with its sign reversed, as follows from linearity when their activity $\activity=-1$ is replaced by our choice $\activity=1$.

\subsubsection{Uniformly active torus with $\boldsymbol{\Damkohler=\curlyO(\epsslend)}$}\label{LRK1_torus}
We retain the uniformly active toroidal geometry and periodic coordinate introduced in Section~\ref{LRK0_torus}, but now take $\Damkohler=\epsslend\curlyB$, with $\curlyB=\curlyO(\epsslend^0)$. The leading problem coincides with PSA, so Eq.~\eqref{LRK0_torus_periodic_mean} gives $\zerothorder{c}_0=2\pi\lambda_{\epsslend}$. This mean is independent of $s$, and all leading angular modes vanish.

At next order, the periodic version of the mean-mode relation in Eq.~\eqref{c_next_LRK1} gives
\begin{gather}
2\firstorder{c}_0(s)=2\curlyB\zerothorder{c}_0(s)\ln\left(\frac{2}{\epsslend}\right) +\curlyB\int_{-1}^{1}\left[\frac{\zerothorder{c}_0(s+q)}{|\bvRo(s,s+q)|}-\frac{\zerothorder{c}_0(s)}{|q|}\right]\dd q \nonumber \\
=\curlyB\zerothorder{c}_0\left[2\ln\left(\frac{2}{\epsslend}\right)+\int_{-1}^{1}\left(\frac{\pi}{2\sin\left(\pi|q|/2\right)}-\frac{1}{|q|}\right)\dd q \right]=4\pi\curlyB\lambda_{\epsslend}^2,
\label{LRK1_torus_next_mean}
\end{gather}
after using the constant leading mean $\zerothorder{c}_0 =2\pi\lambda_\epsslend$, and that the final integral of Eq.~\eqref{LRK1_torus_next_mean} is $\mu_0=2\ln(4/\pi)$ defined in Eq.~\eqref{LRK0_torus_fourier_coefficients}. Reaction contributes only to the mean at this order because the leading concentration is azimuthally uniform. The first cosine correction therefore retains its PSA value, obtained by setting $\Damkohler=0$ in Eq.~\eqref{LRK0_torus_modes}. Collecting the nonzero modes gives
\begin{gather}
\zerothorder{c}_0=2\pi\lambda_{\epsslend}, \quad \firstorder{c}_0=2\pi\curlyB\lambda_{\epsslend}^2, \quad \firstorder{c}_{c,1}=\pi^2(2\lambda_{\epsslend}-3).
\label{LRK1_torus_modes}
\end{gather}
All remaining modes vanish.

Setting $\curlyB=0$ again recovers the uniformly active toroidal PSA solution of \cite{katsamba24a}, with its sign reversed to account for our positive prescribed activity. Moreover, substituting $\Damkohler=\epsslend\curlyB$ into Eq.~\eqref{LRK0_torus_modes} and re-expanding the reconstructed concentration through the first algebraic order in $\epsslend$ recovers Eq.~\eqref{LRK1_torus_modes}.

The same result follows from the formal limit $R\to1/\pi$ of the explicit arc relations in Eq.~\eqref{LRK1_arc}, using $\curlyI_1(1,s)$ from Eq.~\eqref{LRK_I1_circular_arc}. At fixed interior arclength points, the terms involving $\ln(1-s^2)$ cancel, and the leading mean approaches a constant, allowing the next-order correction to be evaluated explicitly. For $\Damkohler=\curlyO(\epsslend^0)$, this cancellation alone does not determine the mean, since the unknown concentration remains inside the integral operator, and we instead use the periodic formulation above.

\section{Saturating reaction kinetics and asymptotic regimes}\label{SRK}
We now consider a surface reaction whose concentration-dependent contribution saturates at sufficiently large concentration. We refer to this model as saturating reaction kinetics (SRK). In dimensional variables, we adopt the Michaelis--Menten functional form used for surface reactions in \cite{tatuleacodrean18},
\begin{gather}
\modactiv(c,\x)=\activity(\x)+\frac{k_1k_2c(\x)}{k_2+k_1c(\x)}.
\label{modactiv_dimensional_SRK}
\end{gather}
Here, $\activity$ is the prescribed background activity, $k_1$ is an effective interfacial capture coefficient and $k_2$ is the limiting reaction flux, with $[k_1]=\mathrm{m\,s^{-1}}$ and $[k_2]=\mathrm{mol\,m^{-2}\,s^{-1}}$. The kinetic coefficients are spatially uniform, while the background activity may vary over the filament surface.

Using the nondimensionalisation introduced in Section~\ref{model}, Eq.~\eqref{modactiv_dimensional_SRK} becomes
\begin{gather}
\modactiv(c,s,\theta)=\activity(s,\theta)+\frac{\Damkohler\,\Lambda\, c(s,\theta)}{\Lambda+\Damkohler\, c(s,\theta)}, \quad \Damkohler=\frac{k_1\maxcrossradius}{D}, \quad \Lambda=\frac{k_2}{[\modactiv]}.
\label{modactiv_dimensionless_SRK}
\end{gather}
The Damk\"ohler number measures the strength of the concentration-dependent reaction relative to diffusion, while $\Lambda$ sets the dimensionless limiting reaction flux. At fixed concentration, the reaction law approaches LRK as $\Lambda\to\infty$ and PSA as $\Damkohler\to0$. We consider four combinations in which each parameter is either of order unity or of order $\epsslend$. The concentration and activity are expanded according to Eq.~\eqref{c_A_eps_expansion}, with logarithmic dependence retained within the algebraic coefficients. The expansions require the reaction-law denominators to remain nonzero and the retained contributions to remain asymptotically ordered.

\subsection{Damk\"ohler and saturation parameters of $\boldsymbol{\curlyO(\epsslend^0)}$}\label{SRK00}
We denote this regime by SRK00, indicating saturating reaction kinetics with $\Damkohler=\curlyO(\epsslend^0)$ and $\Lambda=\curlyO(\epsslend^0)$. Substituting the concentration expansion into Eq.~\eqref{modactiv_dimensionless_SRK} gives
\begin{gather}
\zerothorder{\modactiv}(c,s,\theta)=\activity(s,\theta)+\Damkohler\,\zerothorder{\curlyW}, \quad \firstorder{\modactiv}(c,s,\theta)=\Damkohler\,\firstorder{\curlyW},
\label{activity_expansion_SRK00}
\end{gather}
where
\begin{gather}
\zerothorder{\curlyW}\big(\zerothorder{c}(s,\theta)\big)=\frac{\Lambda\,\zerothorder{c}(s,\theta)}{\Lambda+\Damkohler\,\zerothorder{c}(s,\theta)}, \nonumber \\
\firstorder{\curlyW}\big(\zerothorder{c}(s,\theta),\firstorder{c}(s,\theta)\big)=\frac{\Lambda^2\firstorder{c}(s,\theta)}{\big[\Lambda+\Damkohler\,\zerothorder{c}(s,\theta)\big]^2}.
\label{mappings_SRK00}
\end{gather}
The nonlinear dependence of these mappings on $\zerothorder{c}$ generally couples the Fourier modes, preventing the separate modal relations available for PSA and LRK. The leading and next-order problems are nonlinear and therefore we solve them successively by fixed-point (Picard) iteration, as detailed in Appendix~\ref{appendix_SRK_algorithms}.

\subsection{Damk\"ohler number of $\boldsymbol{\curlyO(\epsslend)}$ and saturation parameter of $\boldsymbol{\curlyO(\epsslend^0)}$}\label{SRK10}
We denote this regime by SRK10 and take
\begin{gather}
\Damkohler=\epsslend\curlyB, \quad \curlyB=\frac{k_1l}{D}=\curlyO(\epsslend^0), \quad \Lambda=\curlyO(\epsslend^0).
\label{scaling_SRK_Da10}
\end{gather}
Substituting this scaling into Eq.~\eqref{modactiv_dimensionless_SRK} and expanding for $\epsslend\curlyB|\zerothorder{c}|/\Lambda\ll1$ gives
\begin{gather}
\zerothorder{\modactiv}(c,s,\theta)=\activity(s,\theta), \quad \firstorder{\modactiv}(c,s,\theta)=\curlyB\,\zerothorder{c}(s,\theta).
\label{activity_expansion_SRK10}
\end{gather}
The leading concentration is the PSA solution given by Eq.~\eqref{c_lead_modes_PSA}, while the next-order correction follows from the weak LRK relations in Eq.~\eqref{c_next_LRK1}. Thus, SRK10 coincides with the LRK1 regime, Section~\ref{LRK1}, through both retained algebraic orders, with saturation entering only at higher order. Both concentration orders are obtained explicitly.

\subsection{Damk\"ohler and saturation parameters of $\boldsymbol{\curlyO(\epsslend)}$}\label{SRK11}
We refer to this regime as SRK11 and write
\begin{gather}
\Damkohler=\epsslend\curlyB, \quad \Lambda=\epsslend\curlyL, \quad \curlyB=\curlyO(\epsslend^0), \quad \curlyL=\frac{k_2}{\epsslend[\modactiv]}=\curlyO(\epsslend^0).
\label{scaling_SRK11}
\end{gather}
Substituting these scalings into Eq.~\eqref{modactiv_dimensionless_SRK} gives
\begin{gather}
\zerothorder{\modactiv}(c,s,\theta)=\activity(s,\theta), \quad \firstorder{\modactiv}(c,s,\theta)=\curlyB\,\zerothorder{\curlyW}\big(\zerothorder{c}\big),
\label{activity_expansion_SRK11}
\end{gather}
where
\begin{gather}
\zerothorder{\curlyW}\big(\zerothorder{c}(s,\theta)\big)=\frac{\curlyL\,\zerothorder{c}(s,\theta)}{\curlyL+\curlyB\,\zerothorder{c}(s,\theta)}.
\label{mapping_SRK11}
\end{gather}
This is the SRK00 mapping in Eq.~\eqref{mappings_SRK00} with $\Damkohler=\epsslend\curlyB$ and $\Lambda=\epsslend\curlyL$, after cancelling the common factor $\epsslend$. The leading concentration is the PSA solution in Eq.~\eqref{c_lead_modes_PSA}. We evaluate the nonlinear first-order activity from this known concentration and compute the correction through Eq.~\eqref{c_next_fourier_modes}, using the Picard implementation described in Appendix~\ref{appendix_SRK_algorithms} with $\zerothorder{c}$ held fixed.

\subsection{Damk\"ohler number of $\boldsymbol{\curlyO(\epsslend^0)}$ and saturation parameter of $\boldsymbol{\curlyO(\epsslend)}$}\label{SRK01}
We denote this regime by SRK01 and take $\Damkohler=\curlyO(\epsslend^0)$ and $\Lambda=\epsslend\curlyL$, with $\curlyL=\curlyO(\epsslend^0)$. Expanding Eq.~\eqref{modactiv_dimensionless_SRK} in $\epsslend$ gives
\begin{gather}
\zerothorder{\modactiv}(c,s,\theta)=\activity(s,\theta), \quad \firstorder{\modactiv}(c,s,\theta)=\curlyL.
\label{activity_expansion_SRK01}
\end{gather}
The leading-order problem coincides with PSA for the background activity $\activity$, while saturation contributes the constant first-order activity $\curlyL$. This SRK01 reduction does not describe the limit $\Damkohler\to0$ at fixed $\Lambda$.

The leading concentration follows from the PSA relations in Eq.~\eqref{c_lead_modes_PSA}. The constant first-order activity has profile-weighted Fourier modes
\begin{gather}
\firstorder{\modactiv}_0(c,s)=2\pi\crossradius(s)\curlyL, \quad \firstorder{\modactiv}_{c,n}(c,s)=\firstorder{\modactiv}_{s,n}(c,s)=0.
\label{activity_modes_SRK01}
\end{gather}
Both activity coefficients are independent of concentration, so the modal equations are linear and explicitly determine the concentration without iteration. Substitution into Eq.~\eqref{c_next_fourier_modes} gives
\begin{gather}
2\firstorder{c}_0(s)=2\pi\crossradius(s)\curlyL L(s)+2\pi\curlyL\curlyI_1(\crossradius,s)-\frac{1}{2}\crossradius(s)\curvature(s)\activity_{c,1}(s) 
-\curlyI_2\big(\crossradius\activity_{c,1},s\big)+\curlyI_3\big(\crossradius\activity_{s,1},s\big), \nonumber \\
\firstorder{c}_{c,1}(s)=\frac{1}{2}\crossradius(s)\curvature(s)\big[L(s)-3\big]\activity_0(s)-\crossradius(s)\curlyI_4\big(\activity_0,s\big), \nonumber \\
\firstorder{c}_{c,n}(s)=\frac{1}{2n(n-1)}\crossradius(s)\curvature(s)\activity_{c,n-1}(s), \quad n\geq2, \nonumber \\
\firstorder{c}_{s,1}(s)=-\crossradius(s)\curlyI_5\big(\activity_0,s\big), \quad \firstorder{c}_{s,n}(s)=\frac{1}{2n(n-1)}\crossradius(s)\curvature(s)\activity_{s,n-1}(s), \quad n\geq2.
\label{c_next_SRK01}
\end{gather}
The additional constant activity changes only the next-order mean mode relative to PSA. The surface concentration is reconstructed using Eqs.~\eqref{fourier_decomp_lead_next} and \eqref{c_A_eps_expansion}.

\section{Validation and results}\label{validation_results}
As in the first part of this work \cite{marangos26a}, we use a slenderness $\epsslend=0.01$ and evaluate the SDT centreline integrals using the panel-midpoint method with $n_S=257$ centreline points and $n_\Theta=360$ azimuthal points. The BEM calculations use a surface mesh with $(n_S,n_\Theta)=(101,36)$. The integration scheme and its accuracy are detailed in the first part of this work.

\begin{figure}
\centering
\begin{subfigure}[t]{0.51\linewidth}
\centering
\begin{tikzpicture}
\centering
\node[inner sep=0, anchor=south west] (img) at (0,0)
{\includegraphics[width=0.945\linewidth]{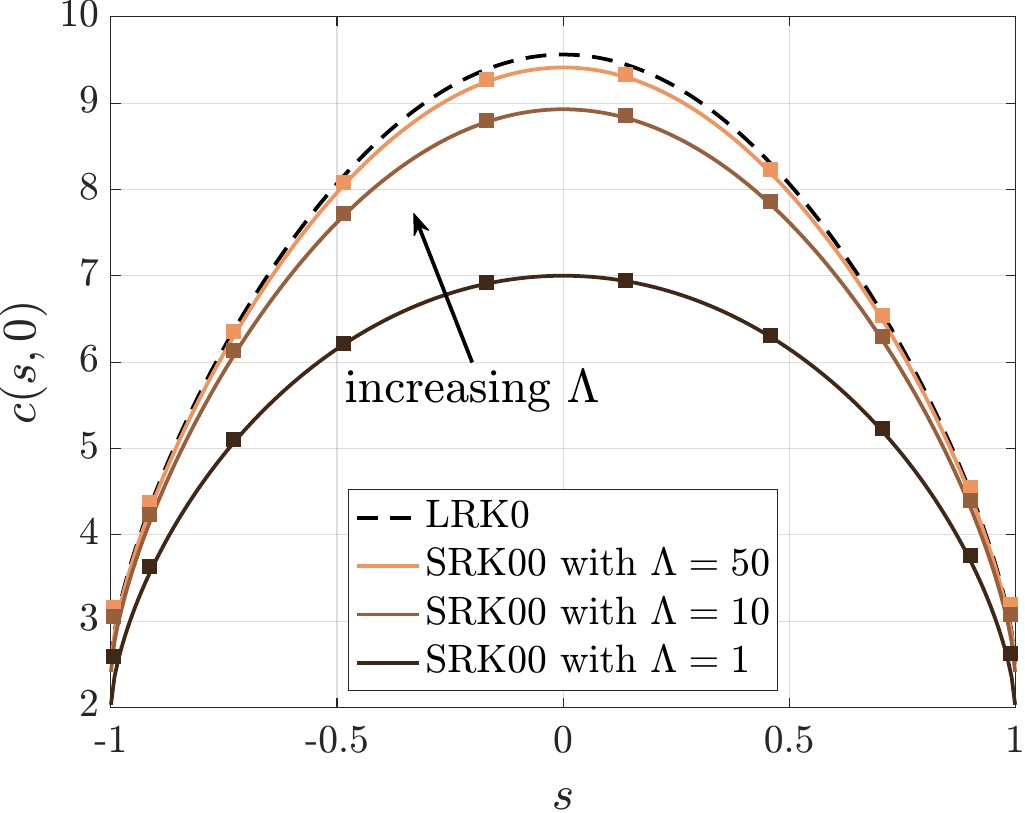}};
\node[anchor=north east, font=\footnotesize] at ([xshift=-0.1cm,yshift=-0.13cm]img.north east) {(a)};
\end{tikzpicture}
\end{subfigure}
\begin{subfigure}[t]{0.47\linewidth}
\centering
\begin{tikzpicture}
\centering
\node[inner sep=0, anchor=south west] (img) at (0,0)
{\includegraphics[width=\linewidth]{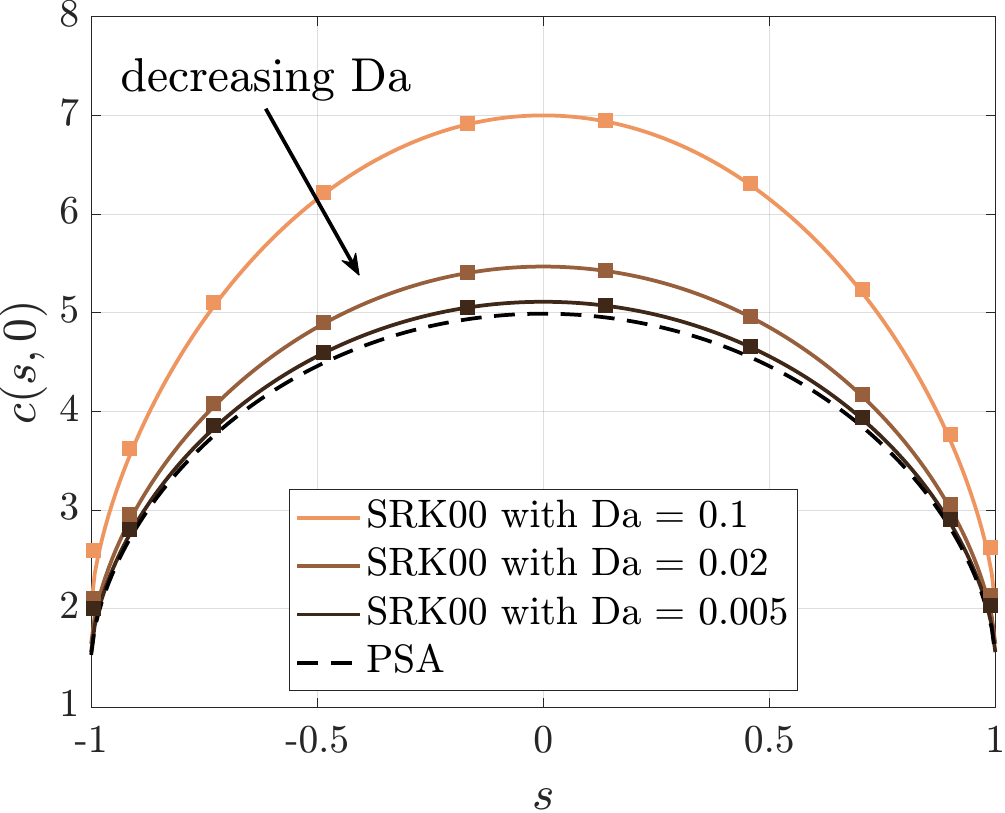}};
\node[anchor=north east, font=\footnotesize] at ([xshift=-0.1cm,yshift=-0.13cm]img.north east) {(b)};
\end{tikzpicture}
\end{subfigure}
\caption{Surface concentration $c(s,0)$ for a prolate spheroid with uniform background activity, illustrating the limiting connections among SRK00, LRK0 and PSA. Solid lines show SRK00 predictions from SDT, and squares denote BEM solutions. (a) At fixed $\Damkohler=0.1$, increasing $\Lambda$ brings SRK00 towards LRK0 (dashed line). (b) At fixed $\Lambda=1$, decreasing $\Damkohler$ brings SRK00 towards PSA (dashed line).}
\label{fig:rk_reductions}
\end{figure}

Fig.~\ref{fig:rk_reductions} illustrates two limiting connections of the saturating reaction law and compares the SDT predictions with BEM solutions. In Fig.~\ref{fig:rk_reductions}(a), increasing $\Lambda$ at fixed $\Damkohler=0.1$ weakens saturation, increasing the surface concentration towards the LRK0 solution. This behaviour is consistent with the recovery of linear reaction kinetics as $\Lambda\to\infty$. In Fig.~\ref{fig:rk_reductions}(b), decreasing $\Damkohler$ at fixed $\Lambda=1$ reduces the concentration-dependent contribution to the surface flux, and the concentration profiles approach the PSA solution as $\Damkohler\to0$. In both panels, SDT and BEM agree closely at the sampled points across the parameter values shown, supporting the accuracy of the reduced description and its consistency with these limiting reaction laws.

\begin{figure}
\centering
\begin{subfigure}[t]{0.51\linewidth}
\centering
\begin{tikzpicture}
\centering
\node[inner sep=0, anchor=south west] (img) at (0,0)
{\includegraphics[width=0.925\linewidth]{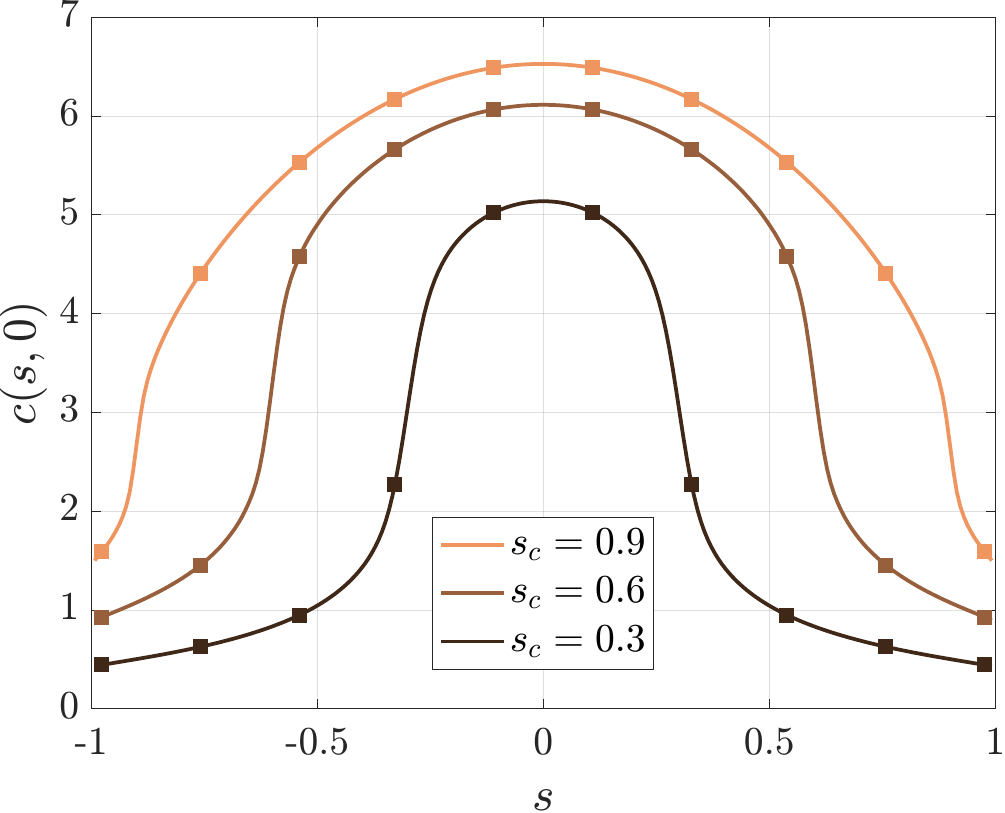}};
\node[anchor=north west, font=\footnotesize] at ([xshift=0.6cm,yshift=-0.14cm]img.north west) {(a)};
\end{tikzpicture}
\end{subfigure}
\begin{subfigure}[t]{0.47\linewidth}
\centering
\begin{tikzpicture}
\centering
\node[inner sep=0, anchor=south west] (img) at (0,0)
{\includegraphics[width=\linewidth]{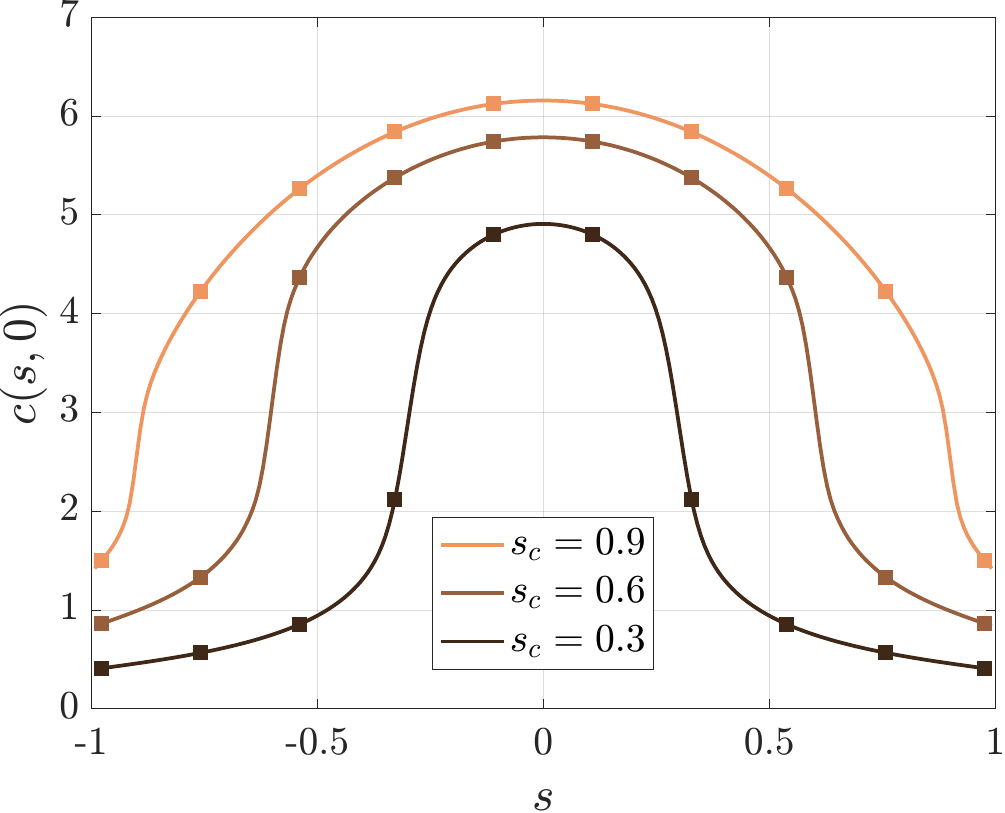}};
\node[anchor=north west, font=\footnotesize] at ([xshift=0.6cm,yshift=-0.14cm]img.north west) {(b)};
\end{tikzpicture}
\end{subfigure}
\caption{Surface concentration $c(s,0)$ for a prolate spheroid with $\Damkohler=0.05$ and background activity $\activity=1$ for $|s|<s_c$ and $\activity=0$ otherwise. Solid lines show the straight-centreline reductions for (a) LRK0 and (b) LRK1, and squares denote the corresponding full SDT solutions. Results are shown for $s_c=0.3$, $0.6$ and $0.9$.}
\label{fig:lrk_str_reductions}
\end{figure}

Fig.~\ref{fig:lrk_str_reductions} compares the straight-centreline reductions with the corresponding full SDT solutions for a prolate spheroid with a central active region. Panels (a) and (b) show the LRK0 reduction of Eqs.~\eqref{LRK0_straight_sph_matrices}--\eqref{LRK0_straight_sph_Cnm} and the LRK1 reduction of Eq.~\eqref{LRK1_straight_sph_matrices}, respectively. In both cases, the reduced and full formulations agree closely at the sampled points for all three active-region widths, supporting the consistency of the straight-centreline reductions. Although the same value $\Damkohler=0.05$ is used, LRK1 predicts slightly lower concentrations than LRK0, consistent with retaining reaction feedback only as a first correction to PSA rather than resolving it self-consistently at leading order. Increasing $s_c$ extends the region of solute production and raises the concentration over both active and inactive portions of the filament. The profiles are symmetric about $s=0$, with their maximum at the centre and a pronounced change in slope near the activity interfaces at $s=\pm s_c$. The nonzero concentration outside the active region reflects nonlocal diffusive transport from the active portion.

\begin{figure}
\centering
\begin{subfigure}[t]{0.51\linewidth}
\centering
\begin{tikzpicture}
\centering
\node[inner sep=0, anchor=south west] (img) at (0,0)
{\includegraphics[width=0.94\linewidth]{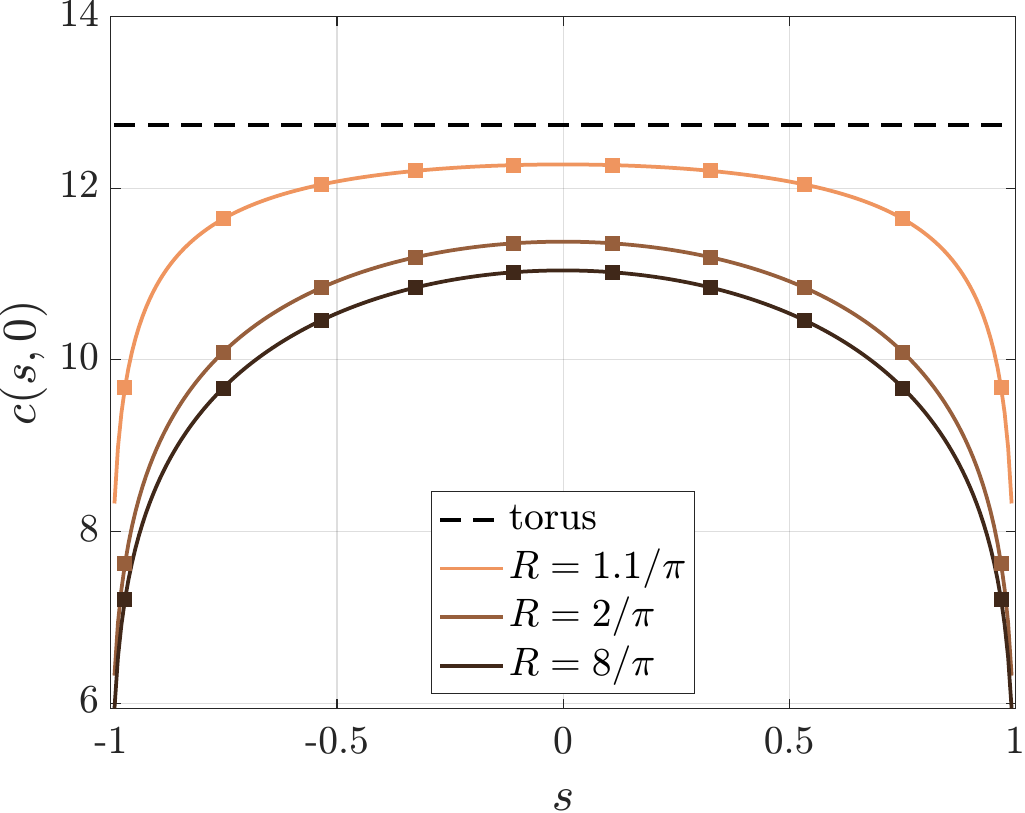}};
\node[anchor=north west, font=\footnotesize] at ([xshift=0.7cm,yshift=-0.15cm]img.north west) {(a)};
\end{tikzpicture}
\end{subfigure}
\begin{subfigure}[t]{0.47\linewidth}
\centering
\begin{tikzpicture}
\centering
\node[inner sep=0, anchor=south west] (img) at (0,0)
{\includegraphics[width=\linewidth]{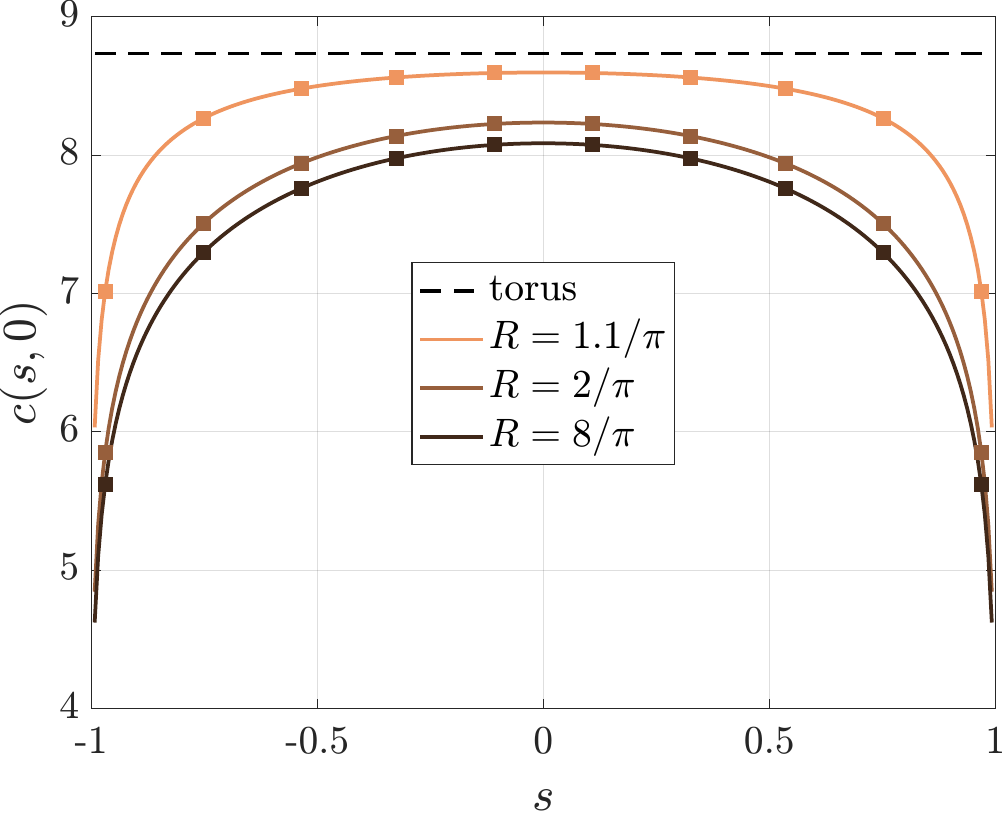}};
\node[anchor=north west, font=\footnotesize] at ([xshift=0.5cm,yshift=-0.35cm]img.north west) {(b)};
\end{tikzpicture}
\end{subfigure}
\caption{Surface concentration $c(s,0)$ for arc-rod filaments with $\Damkohler=0.1$ and uniform background activity. Solid lines show the arc-rod reductions for (a) LRK0 and (b) LRK1, and squares denote the corresponding full SDT solutions. Decreasing $R$ increases the curvature. Dashed lines show the respective toroidal reference solutions, which are uniform along the centreline.}
\label{fig:lrk_arc_reductions}
\end{figure}

Fig.~\ref{fig:lrk_arc_reductions} examines the effect of bending an arc-rod filament under linear reaction kinetics. A similar geometric comparison was presented in the first part of this work \cite{marangos26a}. Here, we compare the reduced LRK0 and LRK1 solutions of Eqs.~\eqref{LRK0_arc} and \eqref{LRK1_arc}, respectively, with the corresponding full SDT solutions. Their close agreement at the sampled points supports the consistency of the arc-rod reductions across the curvatures shown. The case $R=8/\pi$ represents a nearly straight arc. Decreasing $R$ bends the filament and brings arclength-separated portions closer together, strengthening their nonlocal diffusive interactions and increasing the surface concentration. The interior concentration approaches the respective toroidal reference, given by Eqs.~\eqref{LRK0_torus_modes} and \eqref{LRK1_torus_modes}, which is uniform along the centreline. The open arcs retain lower concentrations near their ends, distinguishing them from the closed torus. At the same $\Damkohler=0.1$, LRK1 predicts lower concentrations than LRK0, consistent with treating reaction feedback as a first correction to PSA rather than resolving it self-consistently at leading order.

\begin{figure}
\centering
\begin{subfigure}[t]{0.51\linewidth}
\centering
\begin{tikzpicture}
\centering
\node[inner sep=0, anchor=south west] (img) at (0,0)
{\includegraphics[width=0.94\linewidth]{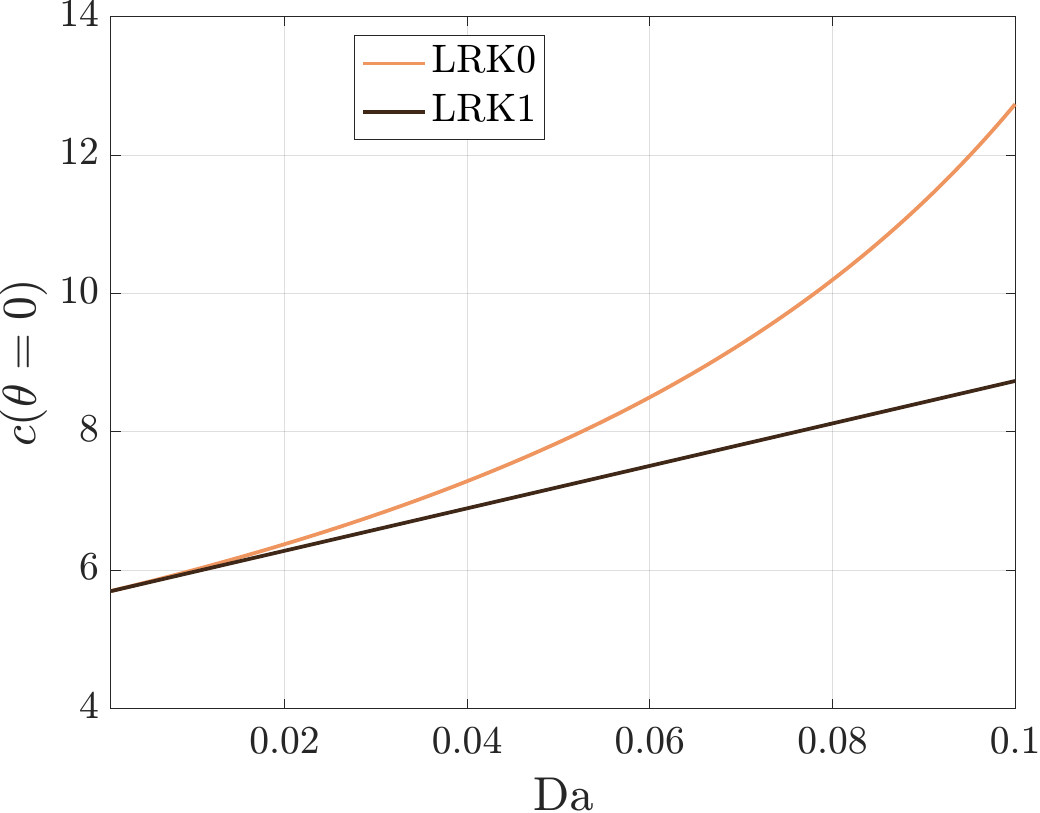}};
\node[anchor=north east, font=\footnotesize] at ([xshift=-0.3cm,yshift=-0.13cm]img.north east) {(a)};
\end{tikzpicture}
\end{subfigure}
\begin{subfigure}[t]{0.48\linewidth}
\centering
\begin{tikzpicture}
\centering
\node[inner sep=0, anchor=south west] (img) at (0,0)
{\includegraphics[width=\linewidth]{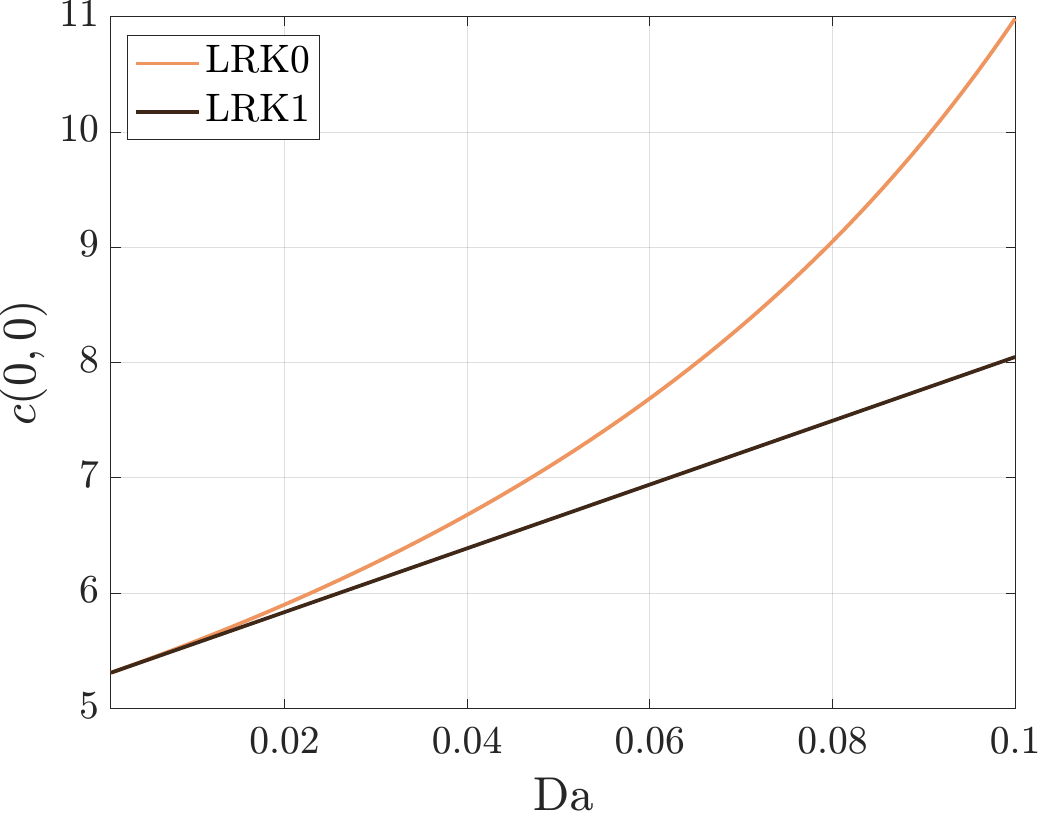}};
\node[anchor=north east, font=\footnotesize] at ([xshift=-0.4cm,yshift=-0.17cm]img.north east) {(b)};
\end{tikzpicture}
\end{subfigure}
\caption{Comparison of LRK0 and LRK1 concentration predictions as functions of $\Damkohler$ for uniform background activity. (a) Surface concentration $c(\theta=0)$ on a torus, independent of position along the centreline. (b) Midpoint surface concentration $c(0,0)$ for a straight rod with a cylindrical radius profile.}
\label{fig:lrk_regime_comparison}
\end{figure}

Fig.~\ref{fig:lrk_regime_comparison} compares the LRK0 and LRK1 predictions for a uniformly active torus and a straight rod with a cylindrical radius profile. For the torus, rotational symmetry makes the concentration independent of position along the centreline, and Fig.~\ref{fig:lrk_regime_comparison}(a) shows its value at $\theta=0$. The LRK1 solution in Eq.~\eqref{LRK1_torus_modes} depends linearly on $\Damkohler$, whereas the LRK0 solution in Eq.~\eqref{LRK0_torus_modes} contains the denominator factors $1-\Damkohler\lambda_\epsslend$ and $1-\Damkohler$, where $\lambda_\epsslend=\ln(8/\epsslend\pi)$. These factors produce the stronger, nonlinear increase seen in LRK0. The first pole of the reduced expression occurs at $\Damkohler=\lambda_\epsslend^{-1}\approx0.18$ for $\epsslend=0.01$, beyond the plotted range. The positive branch connected to PSA lies below this pole, although proximity to it requires separate assessment of the asymptotic validity. Both regimes recover the same PSA value at $\Damkohler=0$, namely $c(\theta=0)=\lambda_\epsslend+\epsslend\pi(2\lambda_\epsslend-3)/2\approx5.67$.

For the straight rod, Fig.~\ref{fig:lrk_regime_comparison}(b) shows the midpoint concentration. LRK1 again depends linearly on $\Damkohler$, while LRK0 exhibits an increasingly steep response through the self-consistent coupling between concentration and surface flux. Both recover $c(0,0)=\ln(2/\epsslend)\approx5.30$ at $\Damkohler=0$. In both geometries, the predictions are close for small $\Damkohler$ but separate as reaction feedback strengthens, with LRK1 giving lower concentrations. This is consistent with LRK1 retaining only the first reaction correction to PSA, while LRK0 incorporates feedback at leading order. The absence of a pole in LRK1 does not imply validity at arbitrary $\Damkohler$, since its weak-reaction ordering must still hold.

\begin{figure}
\centering
\begin{subfigure}[t]{0.51\linewidth}
\centering
\begin{tikzpicture}
\centering
\node[inner sep=0, anchor=south west] (img) at (0,0)
{\includegraphics[width=0.94\linewidth]{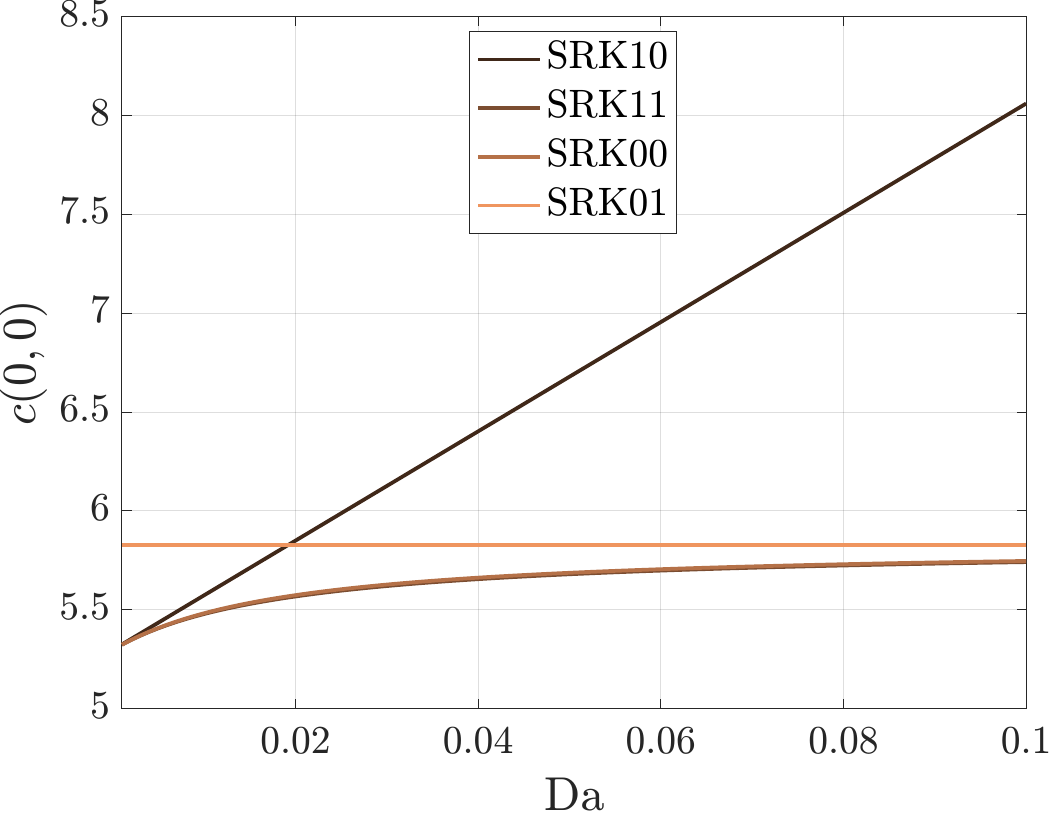}};
\node[anchor=north west, font=\footnotesize] at ([xshift=0.72cm,yshift=-0.13cm]img.north west) {(a)};
\end{tikzpicture}
\end{subfigure}
\begin{subfigure}[t]{0.475\linewidth}
\centering
\begin{tikzpicture}
\centering
\node[inner sep=0, anchor=south west] (img) at (0,0)
{\includegraphics[width=\linewidth]{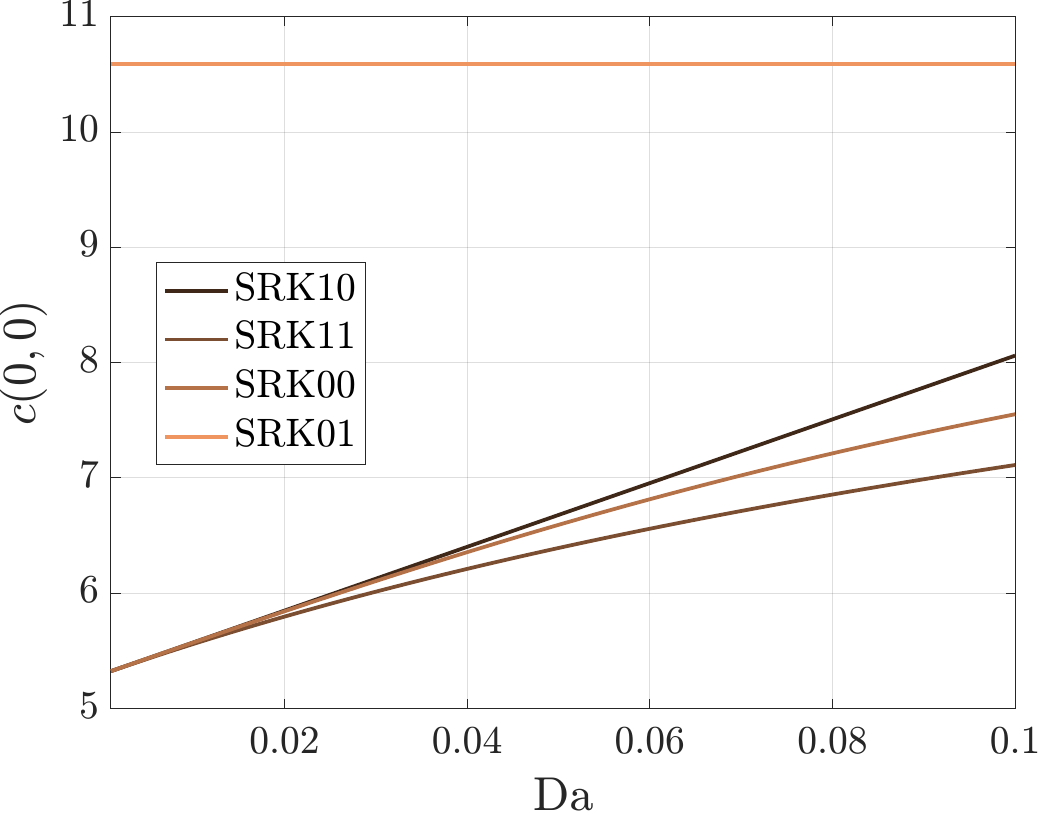}};
\node[anchor=north west, font=\footnotesize] at ([xshift=0.68cm,yshift=-0.33cm]img.north west) {(b)};
\end{tikzpicture}
\end{subfigure}
\caption{Midpoint surface concentration $c(0,0)$ as a function of $\Damkohler$ for a straight filament with hemispherical endcaps and uniform background activity. The four SRK asymptotic reductions are compared at fixed (a) $\Lambda=0.1$ and (b) $\Lambda=1$.}
\label{fig:srk_regime_comparison}
\end{figure}

Fig.~\ref{fig:srk_regime_comparison} compares the four SRK reductions for a uniformly active straight filament with hemispherical endcaps. SRK10 coincides with LRK1 at the retained order and therefore increases linearly with $\Damkohler$, without accounting for saturation. SRK11 retains saturation in the first reaction correction evaluated from the PSA concentration, whereas SRK00 incorporates nonlinear reaction feedback into the leading concentration. SRK01 instead replaces the concentration-dependent flux by its saturated value $\Lambda$, producing a concentration independent of $\Damkohler$ at the retained order.

In Fig.~\ref{fig:srk_regime_comparison}(a), the SRK00 and SRK11 curves nearly overlap and flatten as $\Damkohler$ increases, reflecting saturation of the additional reaction flux. Their close agreement is consistent with the relatively small saturated contribution $\Lambda=0.1$ compared with the unit background activity. SRK10 rises more rapidly because its linear reaction correction omits this saturation. In Fig.~\ref{fig:srk_regime_comparison}(b), increasing $\Lambda$ to unity weakens saturation over the plotted range and permits stronger reaction feedback. The three $\Damkohler$-dependent predictions consequently separate, with SRK00 lying between SRK10 and SRK11. The lower SRK11 concentration is consistent with evaluating the reaction correction from the PSA field rather than incorporating its feedback self-consistently.

The regimes SRK00, SRK10 and SRK11 recover the PSA midpoint concentration $c(0,0)\approx5.296$ as $\Damkohler\to0$. For this straight geometry and uniform background activity, SRK01 gives $(1+\Lambda)$ times the PSA concentration, yielding the horizontal levels $c(0,0)\approx5.826$ and $10.592$ in panels (a) and (b), respectively. This horizontal branch does not describe the limit $\Damkohler\to0$ at fixed $\Lambda$, since its saturated-flux approximation requires $\Damkohler c\gg\Lambda$. Likewise, SRK10 requires $\Damkohler c/\Lambda\ll1$ to neglect saturation. The curves therefore compare distinct asymptotic reductions rather than four equally valid approximations throughout the plotted range. In particular, $\Lambda=1$ corresponds to $\curlyL=100$ under the scaling $\Lambda=\epsslend\curlyL$, so the assumed small saturation parameter underlying SRK11 and SRK01 is not realised in Fig.~\ref{fig:srk_regime_comparison}(b).

\section{Discussion}\label{discussion}

This paper determines how the asymptotic scaling of linear and saturating
surface reaction laws relative to fibre slenderness controls the
surface-concentration response, and hence selects the appropriate reduced
model, for chemically active filaments. Part~I~\cite{marangos26a} developed the generalised
SDT framework, including prescribed activity and leading-order linear
reaction kinetics. Here, we identify the distinguished kinetic scalings
required when the surface flux depends on the local concentration, and derive
analytical reference solutions for canonical fibre geometries. The central
conclusion is that the relevant reduced problem is selected not by the
Damköhler number alone, but by its magnitude relative to the slenderness
$\epsslend$ and, for saturating kinetics, by the corresponding scaling of the
saturation parameter $\Lambda$. This ordering determines whether reaction
feedback changes the leading surface-concentration field, merely perturbs the
prescribed-activity field, or is capped by saturation. The distinction is
essential because the logarithmically enhanced, nonlocal diffusive coupling
of a slender body allows an apparently weak reaction contribution to affect a
retained asymptotic order.

For linear reaction kinetics, the central behavioural distinction is between
self-consistent feedback and a perturbative response. In LRK0, with
$\Damkohler=O(\epsslend^0)$, reaction feedback modifies the leading
concentration field: the concentration generated along the filament changes
the local flux, which in turn alters the concentration throughout the
nonlocally coupled body. This gives the stronger, nonlinear dependence on
$\Damkohler$ seen in the canonical reference geometries. In LRK1, with
$\Damkohler=O(\epsslend)$, the leading field remains the
prescribed-surface-activity solution and reaction produces only a
first-order, linear departure from it. The two descriptions therefore agree
only in the genuinely weak-feedback limit. As feedback strengthens, the
LRK1 reference solutions lie below their LRK0 counterparts because they do
not update the leading field self-consistently. Thus, LRK1 is not merely a
small-$\Damkohler$ approximation to be used indiscriminately, but a distinct
asymptotic balance with its own domain of validity.

Saturating kinetics further distinguishes how reaction feedback is expressed. Nonlinear feedback is retained by
SRK00 in the leading concentration field; SRK10
gives its weak, unsaturated limit; SRK11 retains a weak but
saturation-limited correction; and SRK01 gives a saturated-flux contribution
that is independent of $\Damkohler$ at the retained order. These distinctions
are visible directly in the concentration response. Saturation limits the
additional reaction flux and suppresses the continued increase predicted by
unsaturated linear kinetics, causing the SRK00 and SRK11 solutions to flatten
as $\Damkohler$ increases when the limiting flux is small. By contrast, SRK10
continues to increase linearly at the retained order because it does not yet
resolve saturation. As the finite-flux constraint becomes inactive, the
behaviour approaches that of linear reaction kinetics. The ordering of
$\Damkohler$ and $\Lambda$ relative to $\epsslend$ therefore identifies not
only the appropriate equations, but whether reaction feedback is leading,
perturbative, or effectively capped.

The results also show that reaction kinetics and filament geometry are
intrinsically coupled. Curvature and global centreline shape alter the
nonlocal diffusive field, thereby changing both the local concentration and
the strength of the reaction feedback. As an arc bends towards a closed loop,
arclength-separated portions communicate more strongly through diffusion and
the interior concentration rises towards the toroidal value, while the ends
of an open filament retain a lower concentration. Consequently,
geometrically distinct filaments with identical background activity and
kinetic parameters can exhibit different surface concentrations and effective
reaction rates. The straight-filament, arc-rod and toroidal solutions
therefore serve not only as analytical benchmarks, but also as model problems
that reveal how global geometry regulates reaction-diffusion feedback.

The present formulation is deliberately restricted to an isolated, slender
filament in an unbounded domain, with quasi-steady diffusion and prescribed
centreline geometry. Within this setting, it provides an efficient alternative
to repeated fully resolved three-dimensional calculations while retaining
surface patterning, three-dimensional shape and nonlinear reaction kinetics.
Relaxing these assumptions will introduce further physical couplings, but the
separation between local kinetic laws and nonlocal slender-body diffusion
developed here provides a natural basis for their treatment.

At a more mathematical level, Part~II turns the reduced boundary-response
description of Part~I into a nonlinear problem on the centreline. If
$\mathcal{N}_{\epsslend}$ denotes the angularly resolved
Neumann-to-Dirichlet map represented asymptotically by SDT, then a local
kinetic law gives, schematically,
$c=\mathcal{N}_{\epsslend}[A+\Phi(c)]$. Linear kinetics therefore produces
a resolvent problem for $I-\mathcal{N}_{\epsslend}\mathcal{K}$, whereas
saturating kinetics gives a nonlinear fixed-point problem whose
linearisation contains $I-\mathcal{N}_{\epsslend}\Phi'(c)$. The
distinguished regimes derived here specify when these operators enter the
leading thin-fibre limit and when they are only perturbative. This suggests
questions of uniform thin-domain limits, solvability and spectral
sensitivity for semilinear Robin problems on curved tubes. The Legendre and
Fourier reductions for straight and closed fibres provide natural test
cases in which the geometry-dependent spectrum of the reduced operator is
explicit. We do not pursue such analysis here, but SDT provides a concrete
asymptotic setting for it.

Together, Part~I and the present work provide a unified SDT framework for
reactive slender bodies. Part~I establishes the general geometric and modal description, while Part~II identifies the kinetic reductions, their limiting behaviour and their domains of validity. The resulting hierarchy enables
systematic studies of chemically active filaments in which surface chemistry,
slender geometry and long-range diffusion remain coupled at controlled
asymptotic order.

\appendix
\section{Useful integrals}\label{appendix_useful_integrals}
\subsection{Legendre eigenvalue identity}\label{appendix_legendre_eigenvalue_identity}
Here, we present a proof for the Legendre eigenvalue identity which is given by
\begin{gather}
\curlyI_1(P_m,s)= \int_{-1}^{1} \frac{P_m (\sdum)-P_m (s)}{|\sdum-s|} \dd\sdum=-2H_m P_m(s), \quad H_m =\sum_{j=1}^{m} \frac{1}{j} ,\quad H_0 =0,
\label{appendix_legendre_eigenvalue_identity_target}
\end{gather}
where $P_m$ is the Legendre polynomial of order $m$. The result of Eq.~\eqref{appendix_legendre_eigenvalue_identity_target} can be proven by induction. Starting from $m=0$ and $m=1$ we can clearly see that the equation is true, using that $P_0 (s)=1$ and $P_1 (s)=s$. Next, assuming Eq.~\eqref{appendix_legendre_eigenvalue_identity_target} is true for all $m\le k$, we calculate
\begin{gather}
\curlyI_1(P_{k+1} ,s) =\frac{2k+1}{k+1} \int_{-1}^{1} \frac{\sdum P_k (\sdum)-sP_k (s)}{|\sdum-s|} \dd\sdum +\frac{2k}{k+1} H_{k-1} P_{k-1} (s),
\label{appendix_legendre_eigenvalue_identity_1}
\end{gather}
after using the Bonnet’s recurrence relation from Eq.~8.914(1) of~\cite{gradshteyn07} and Eq.~\eqref{appendix_legendre_eigenvalue_identity_target}. For the integral of the right-hand side we add and subtract $sP_k (\sdum)$ within the integrand numerator and use Eq.~\eqref{appendix_legendre_eigenvalue_identity_target} to get
\begin{gather}
\curlyI_1(P_{k+1} ,s) = \frac{2k+1}{k+1} \int_{-1}^{1} \text{sgn}(\sdum-s) P_k (\sdum)\dd\sdum 
-\frac{2}{k+1} \bigg(s(2k+1)H_k P_k (s)-kH_{k-1} P_{k-1} (s)\bigg).
\label{appendix_legendre_eigenvalue_identity_2}
\end{gather}
Next, to compute the first integral of the right-hand side we split the integral to evaluate the sign function appropriately and use
\begin{gather}
(2k+1)P_k (s)=P_{k+1}^{\prime} (s)-P_{k-1}^{\prime} (s).
\label{appendix_legendre_eigenvalue_identity_3}
\end{gather}
This identity can be derived by differentiating Eq.~8.914(2) and using Eq.~8.910(1) of~\cite{gradshteyn07}. Therefore, by substituting Eq.~\eqref{appendix_legendre_eigenvalue_identity_3} into Eq.~\eqref{appendix_legendre_eigenvalue_identity_2} we get
\begin{gather}
\int_{-1}^{1} \frac{P_{k+1} (\sdum)-P_{k+1} (s)}{|\sdum-s|} \dd\sdum= -2H_{k+1} P_{k+1} (s),
\label{appendix_legendre_eigenvalue_identity_4}
\end{gather}
after using Bonnet’s recurrence relation from Eq.~8.914(1) of~\cite{gradshteyn07} and basic recurrence properties of $H_m$. This concludes the induction proof.


\subsection{Logarithm-Legendre integral}\label{appendix_log_legendre_integral}
Here, we compute the integral involving logarithmic and Legendre functions of the form
\begin{gather}
Q_{n,m} =\int_{-1}^{1} P_n(s) P_m(s)\ln\big(1-s^2 \big)\dd s.
\label{appendix_ln_Pn_Pm_integral_defn}
\end{gather}
It is clear that when $n+m$ is odd then integrand is odd and thus $Q_{n,m} =0$. The next special case we consider is $n\ne m$ for $n+m$ even. We start from Eq.~8.910(1) of~\cite{gradshteyn07}
\begin{gather}
\frac{\dd}{\dd s} \bigg[\big(1-s^2 \big)\big(P_m P_{n}^{\prime} -P_n P_{m}^{\prime} \big)\bigg]+\Big[n(n+1)-m(m+1)\Big]P_n P_m =0,
\label{appendix_legendre_identity_1}
\end{gather}
and multiply it with $\ln\big(1-s^2 \big)$ and integrate it in $-1<s<1$ to get
\begin{gather}
\Big[n(n+1)-m(m+1)\Big]Q_{n,m} =2(K_{n,m} -K_{m,n} ),\quad \text{for } K_{n,m} =\int_{-1}^{1} sP_n P_{m}^{\prime} \dd s,
\label{appendix_legendre_identity_2}
\end{gather}
after integrating by parts and using $a\ln a\to0$ as $a\to0$. To evaluate $K_{n,m}$, we use Eq.~8.915(3) of~\cite{gradshteyn07} to eliminate $sP'_m$, together with the orthogonality relation in Eq.~\eqref{LRK_straight_legendre_identities}. For $n\ne m$ and even $n+m$, we obtain
\begin{gather}
K_{n,m}=2\sum_{k=0}^{\lfloor(m-2)/2\rfloor}\delta_{n,m-2k-2}=\begin{cases} 2, & n\le m-2, \\ 0, & n>m-2, \end{cases}
\label{appendix_Knm_expression}
\end{gather}
where an empty sum is zero. Under these restrictions, $K_{n,m}-K_{m,n}=2\operatorname{sgn}(m-n)$, and Eq.~\eqref{appendix_legendre_identity_2} becomes
\begin{gather}
Q_{n,m} =-\frac{4}{|n-m|(n+m+1)},\quad \text{for }n\ne m\ \text{and } n+m\ \text{even}.
\label{appendix_Qnm}
\end{gather}
It remains to calculate $Q_{n,n}$. We will prove this by induction on
\begin{gather}
Q_{n,n} =\frac{4}{2n+1} \bigg(\ln2+2H_n -2H_{2n+1} +\frac{1}{2n+1} \bigg),\quad n=0,1,2,\dots
\label{appendix_Qnn_induction_target}
\end{gather}
where $H_n$ is defined in Eq.~\eqref{appendix_legendre_eigenvalue_identity_target}. Starting from $n=0$, we substitute $s=\cos\phi$ in Eq.~\eqref{appendix_ln_Pn_Pm_integral_defn} to get
\begin{gather}
Q_{0,0} =4\int_{0}^{\pi/2} \sin\phi\ln(\sin\phi)\dd\phi=4\big(\ln2-1\big),
\label{appendix_Q00_case}
\end{gather}
using Eq.~4.384(5) of~\cite{gradshteyn07}. Direct integration with $P_1(s)=s$ also gives $Q_{1,1}=\frac{4}{3}\ln2-\frac{16}{9}$. These values verify Eq.~\eqref{appendix_Qnn_induction_target} for $n=0$ and $n=1$.

To derive the recurrence relation for $n\ge1$, we use the Legendre recurrence in Eq.~8.914(1) of~\cite{gradshteyn07}. We multiply its degree-$n$ form by $P_{n+1}(s)\ln(1-s^2)$ and its degree-$(n+1)$ form by $P_n(s)\ln(1-s^2)$, then integrate over $-1<s<1$. Equating the two expressions for the same integral gives
\begin{gather}
\int_{-1}^{1} sP_n (s)P_{n+1} (s)\ln\big(1-s^2 \big)\dd s \nonumber \\
=\frac{n+1}{2n+1} Q_{n+1,n+1} +\frac{n}{2n+1} Q_{n+1,n-1} =\frac{n+2}{2n+3} Q_{n+2,n} +\frac{n+1}{2n+3} Q_{n,n} .
\label{appendix_recurrence_relation_1}
\end{gather}
Next, we evaluate $Q_{n+1,n-1}$ and $Q_{n+2,n}$ from Eq.~\eqref{appendix_Qnm} and get the recurrence relation
\begin{gather}
Q_{n+1,n+1} =\frac{2n+1}{2n+3} Q_{n,n} -\frac{4}{(n+1)(2n+1)(2n+3)^2} ,
\label{appendix_recurrence_relation}
\end{gather}
from Eq.~\eqref{appendix_recurrence_relation_1}. Assuming Eq.~\eqref{appendix_Qnn_induction_target} holds for an integer $n\ge1$, substitution into Eq.~\eqref{appendix_recurrence_relation} gives
\begin{gather}
Q_{n+1,n+1} =\frac{4}{2n+3} \bigg(\ln2+2H_{n+1} -2H_{2n+3} +\frac{1}{2n+3} \bigg),
\label{appendix_induction_result}
\end{gather}
after using basic properties of $H_n$ such as $H_{n+1} =\frac{1}{n+1} +H_n$. This completes the proof and thus Eq.~\eqref{appendix_Qnn_induction_target} is true. Therefore we gather all the results to 
\begin{gather}
Q_{n,m} =\begin{cases}
0,\quad \text{if }n+m\ \text{is odd}, \\
-\displaystyle{\frac{4}{|n-m|(n+m+1)}} ,\quad \text{if }n+m\ \text{is even with }n\ne m, \\
\displaystyle{\frac{4}{2n+1}} \Big(\ln2+2H_n -2H_{2n+1} +\frac{1}{2n+1} \Big),\quad n=m.
\end{cases}
\label{appendix_ln_Pn_Pm_integral}
\end{gather}


\subsection{$\boldsymbol{C_{n,m}}$ integral}\label{appendix_Cnm_integral}
Here, we introduce a computational scheme for the integral
\begin{gather}
C_{n,m} =\int_{-1}^{1} \frac{P_n (s)P_m (s)}{\sqrt{1-s^2}} \dd s.
\label{Cnm_integral_defn}
\end{gather}
First, it is clear that $C_{n,m}=0$ whenever $n+m$ is odd. Also, we can see that the matrix is symmetric i.e. $C_{n,m} =C_{m,n}$. To calculate the integral of Eq.~\eqref{Cnm_integral_defn}, we use the Gauss–Chebyshev quadrature rule of the first kind over $Q$ nodes, described from
\begin{gather}
\int_{-1}^{1} \frac{f(s)}{\sqrt{1-s^2}} \dd s \approx \frac{\pi}{Q} \sum_{k=1}^{Q} f(x_k),\ \text{for}\ x_k =\cos\bigg(\frac{2k-1}{2Q} \pi\bigg),
\label{gauss_chebyshev_quad_rule_first_kind}
\end{gather}
which is exact when $\deg(f)\le2Q-1$. Given that $f(s)=P_n (s)P_m (s)$ is a polynomial of degree $n+m$, then choosing $Q=T+1$ guarantees exactness for the integral of Eq.~\eqref{Cnm_integral_defn} ($T$ is the truncation parameter of the linear system).


\section{Numerical solution for saturating reaction kinetics}\label{appendix_SRK_algorithms}
The LRK0 iteration is described in Appendix~C of \cite{marangos26a}. LRK1 and SRK10 follow explicitly from Eqs.~\eqref{c_lead_modes_PSA} and \eqref{c_next_LRK1}. SRK01 likewise requires no iteration, combining the PSA leading solution with the correction in Eq.~\eqref{c_next_SRK01}.

Below, we describe SRK00 and SRK11. SRK00 requires a nonlinear leading-order solve, followed by a linear next-order solve with the leading concentration fixed. SRK11 uses the known PSA leading concentration to evaluate its nonlinear first-order activity. The prescribed activity and geometry remain fixed over the iterations, and quadrature and evaluation-point restrictions follow \cite{marangos26a}. We retain $N$ nonzero angular harmonics, choosing sufficient azimuthal resolution for the modes and nonlinear activity. The nonlinear reaction functions are decomposed numerically into Fourier modes using $\curlyF_{\theta_m}$.


\subsection{SRK with Damk\"ohler and saturation parameters of order $\boldsymbol{\epsslend^0}$}\label{appendix_SRK00}
The SRK00 calculation is initialised using the PSA solution at $\Damkohler=0$ from Eqs.~\eqref{c_lead_modes_PSA} and \eqref{c_next_PSA}. Together with the prescribed activity and geometry, the quantities required are
\begin{gather}
\zerothorder{c}, \quad \firstorder{c}, \quad \firstorder{c}_0, \quad \firstorder{c}_{c,n}, \quad \firstorder{c}_{s,n}, \quad \crossradius, \quad L=\ln\left(\frac{4(1-s^2)}{\epsslend^2\crossradius^2}\right), \nonumber \\
\activity_0, \quad \activity_{c,n}, \quad \activity_{s,n}, \quad \rc, \quad \norhat, \quad \binorhat, \quad \curvature, \quad \thetators.
\label{appendix_SRK00_initialisation}
\end{gather}
We approach the target Damk\"ohler number through equally spaced values $\Damkohler_{(d)}$, starting from zero and holding $\Lambda$ fixed. The continuation index $d$ labels these parameter values, while $k$ labels Picard iterations at a fixed value. Each subsequent continuation value is initialised using the converged concentrations from the preceding calculation. We solve the leading-order and next-order problems successively, restarting the iteration index for each loop. Superscripts denote algebraic orders in $\epsslend$, and spatial arguments are suppressed below.

For the leading-order calculation, we evaluate $\zerothorder{\curlyW}_{(k)}$ at $\zerothorder{c}_{(k)}$ from Eq.~\eqref{mappings_SRK00} using the current concentration and compute its Fourier modes,
\begin{gather}
\Big[\zerothorder{\curlyQ}_{0,(k)},\zerothorder{\curlyQ}_{c,n,(k)},\zerothorder{\curlyQ}_{s,n,(k)}\Big]=\curlyF_{\theta_m}\Big[2\pi\crossradius\zerothorder{\curlyW}_{(k)}\Big].
\label{appendix_SRK00_leading_reaction_projection}
\end{gather}
Using Eq.~\eqref{activity_expansion_SRK00}, we then obtain the leading modified-activity modes,
\begin{gather}
\zerothorder{\modactiv}_{0,(k)}=\activity_0+\Damkohler_{(d)}\zerothorder{\curlyQ}_{0,(k)}, \nonumber \\
\zerothorder{\modactiv}_{c,n,(k)}=\activity_{c,n}+\Damkohler_{(d)}\zerothorder{\curlyQ}_{c,n,(k)}, \quad \zerothorder{\modactiv}_{s,n,(k)}=\activity_{s,n}+\Damkohler_{(d)}\zerothorder{\curlyQ}_{s,n,(k)}.
\label{appendix_SRK00_leading_activity_modes}
\end{gather}
The concentration modes are updated using Eq.~\eqref{c_lead_fourier_modes}, and the leading concentration is reconstructed according to Eq.~\eqref{fourier_decomp_lead_next},
\begin{gather}
\zerothorder{c}_{0,(k+1)}=\frac{1}{2}\left[\zerothorder{\modactiv}_{0,(k)}L+\curlyI_1\big(\zerothorder{\modactiv}_{0,(k)},s\big)\right], \nonumber \\
\zerothorder{c}_{c,n,(k+1)}=\frac{1}{n}\zerothorder{\modactiv}_{c,n,(k)}, \quad \zerothorder{c}_{s,n,(k+1)}=\frac{1}{n}\zerothorder{\modactiv}_{s,n,(k)}, \nonumber \\
2\pi\zerothorder{c}_{(k+1)}=\zerothorder{c}_{0,(k+1)}+\sum_{n=1}^{N}\Big[\zerothorder{c}_{c,n,(k+1)}\cos(n\theta_m)+\zerothorder{c}_{s,n,(k+1)}\sin(n\theta_m)\Big].
\label{appendix_SRK00_leading_mode_update}
\end{gather}
The leading-order loop terminates when the maximum scaled change in $\zerothorder{c}$ over the surface evaluation points falls below a prescribed tolerance. At each point, the absolute change is divided by the larger of unity and the magnitude of the previous iterate.

After convergence, we recompute the leading modified-activity modes and evaluate the geometric integrals $\curlyI_2$, $\curlyI_3$, $\curlyI_4$ and $\curlyI_5$ with the arguments specified in Eq.~\eqref{c_next_fourier_modes}. Their arguments are suppressed below, and these quantities remain fixed throughout the next-order iteration. We evaluate $\firstorder{\curlyW}_{(k)}$ from Eq.~\eqref{mappings_SRK00} using the converged leading concentration and the current next-order iterate, then compute
\begin{gather}
\Big[\firstorder{\modactiv}_{0,(k)},\firstorder{\modactiv}_{c,n,(k)},\firstorder{\modactiv}_{s,n,(k)}\Big]=\curlyF_{\theta_m}\Big[2\pi\crossradius\Damkohler_{(d)}\firstorder{\curlyW}_{(k)}\Big].
\label{appendix_SRK00_next_activity_projection}
\end{gather}
Since the leading concentration is fixed, this mapping is linear in the next-order iterate. Substitution into Eq.~\eqref{c_next_fourier_modes} gives
\begin{gather}
\firstorder{c}_{0,(k+1)}=\frac{1}{2}\left[\firstorder{\modactiv}_{0,(k)}L+\curlyI_1\big(\firstorder{\modactiv}_{0,(k)},s\big)\right]-\frac{\crossradius\curvature}{4}\zerothorder{\modactiv}_{c,1}-\frac{1}{2}\curlyI_2+\frac{1}{2}\curlyI_3, \nonumber \\
\firstorder{c}_{c,1,(k+1)}=\firstorder{\modactiv}_{c,1,(k)}+\frac{\crossradius\curvature}{2}(L-3)\zerothorder{\modactiv}_0-\crossradius\curlyI_4, \quad \firstorder{c}_{s,1,(k+1)}=\firstorder{\modactiv}_{s,1,(k)}-\crossradius\curlyI_5, \nonumber \\
\firstorder{c}_{c,n,(k+1)}=\frac{1}{n}\firstorder{\modactiv}_{c,n,(k)}+\frac{\crossradius\curvature}{2n(n-1)}\zerothorder{\modactiv}_{c,n-1}, \quad n\ge2, \nonumber \\
\firstorder{c}_{s,n,(k+1)}=\frac{1}{n}\firstorder{\modactiv}_{s,n,(k)}+\frac{\crossradius\curvature}{2n(n-1)}\zerothorder{\modactiv}_{s,n-1}, \quad n\ge2.
\label{appendix_SRK00_next_mode_update}
\end{gather}
The updated next-order concentration is reconstructed as
\begin{gather}
2\pi\firstorder{c}_{(k+1)}=\firstorder{c}_{0,(k+1)}+\sum_{n=1}^{N}\Big[\firstorder{c}_{c,n,(k+1)}\cos(n\theta_m)+\firstorder{c}_{s,n,(k+1)}\sin(n\theta_m)\Big].
\label{appendix_SRK00_next_reconstruction}
\end{gather}
The next-order loop terminates when the maximum scaled change in $\firstorder{c}$ falls below the prescribed tolerance, using the same scaling as for the leading-order loop. Once both calculations converge, their solutions initialise the next continuation value.

Each loop has a maximum iteration count, and reaching this limit without satisfying the tolerance is treated as failure to converge. Continuation supplies initial guesses but does not guarantee convergence of the Picard updates. At the target Damk\"ohler number, the converged fields are combined according to Eq.~\eqref{c_A_eps_expansion}.


\subsection{SRK with Damk\"ohler and saturation parameters of order $\boldsymbol{\epsslend}$}\label{appendix_SRK11}
The SRK11 calculation uses the prescribed activity and geometry listed in Eq.~\eqref{appendix_SRK00_initialisation}. The concentration fields are initialised from the PSA relations in Eqs.~\eqref{c_lead_modes_PSA} and \eqref{c_next_PSA}. Since the leading activity remains prescribed, the leading concentration and its Fourier modes are given directly by Eq.~\eqref{c_lead_modes_PSA} and remain fixed throughout the calculation.

We approach the target value of $\curlyB$ through equally spaced continuation values $\curlyB_{(d)}$, starting from zero and holding $\curlyL$ fixed. At each value, we evaluate the mapping $\zerothorder{\curlyW}$ in Eq.~\eqref{mapping_SRK11} using the known leading concentration. The first-order activity modes then follow from Eq.~\eqref{activity_expansion_SRK11},
\begin{gather}
\Big[\firstorder{\modactiv}_0,\firstorder{\modactiv}_{c,n},\firstorder{\modactiv}_{s,n}\Big]=\curlyF_{\theta_m}\Big[2\pi\crossradius\curlyB_{(d)}\zerothorder{\curlyW}\big(\zerothorder{c}\big)\Big].
\label{appendix_SRK11_activity_projection}
\end{gather}
These modes are evaluated once at each continuation value and remain fixed during the next-order calculation. The geometric integrals are evaluated using the prescribed activity modes, with the arguments specified in Eq.~\eqref{c_next_PSA}, and remain unchanged throughout continuation.

Using the same Picard notation as in Section~\ref{appendix_SRK00}, substitution into Eq.~\eqref{c_next_fourier_modes} gives
\begin{gather}
\firstorder{c}_{0,(k+1)}=\frac{1}{2}\left[\firstorder{\modactiv}_0L+\curlyI_1\big(\firstorder{\modactiv}_0,s\big)\right]-\frac{\crossradius\curvature}{4}\activity_{c,1}-\frac{1}{2}\curlyI_2+\frac{1}{2}\curlyI_3, \nonumber \\
\firstorder{c}_{c,1,(k+1)}=\firstorder{\modactiv}_{c,1}+\frac{\crossradius\curvature}{2}(L-3)\activity_0-\crossradius\curlyI_4, \quad \firstorder{c}_{s,1,(k+1)}=\firstorder{\modactiv}_{s,1}-\crossradius\curlyI_5, \nonumber \\
\firstorder{c}_{c,n,(k+1)}=\frac{1}{n}\firstorder{\modactiv}_{c,n}+\frac{\crossradius\curvature}{2n(n-1)}\activity_{c,n-1}, \quad n\ge2, \nonumber \\
\firstorder{c}_{s,n,(k+1)}=\frac{1}{n}\firstorder{\modactiv}_{s,n}+\frac{\crossradius\curvature}{2n(n-1)}\activity_{s,n-1}, \quad n\ge2.
\label{appendix_SRK11_mode_update}
\end{gather}
The arguments of the geometric integrals are suppressed as in Section~\ref{appendix_SRK00}. The updated next-order concentration is reconstructed using
\begin{gather}
2\pi\firstorder{c}_{(k+1)}=\firstorder{c}_{0,(k+1)}+\sum_{n=1}^{N}\Big[\firstorder{c}_{c,n,(k+1)}\cos(n\theta_m)+\firstorder{c}_{s,n,(k+1)}\sin(n\theta_m)\Big].
\label{appendix_SRK11_next_reconstruction}
\end{gather}
The loop terminates when the maximum scaled change in $\firstorder{c}$ falls below the prescribed tolerance, using the scaling defined in Section~\ref{appendix_SRK00}. The converged correction supplies the initial guess at the next continuation value.

Since the first-order activity depends only on the known leading concentration, the right-hand sides of Eq.~\eqref{appendix_SRK11_mode_update} are independent of the current next-order iterate. The displayed unrelaxed update therefore determines the correction in one step, with a further identical update confirming the stopping criterion. At the target value of $\curlyB$, the leading concentration and next-order correction are combined according to Eq.~\eqref{c_A_eps_expansion}.

\section*{Acknowledgments}
The authors thank Dr Ursy Makanga for valuable discussions on the topic. PK and CM acknowledge funding from the Research and Innovation Foundation of the Republic of Cyprus under Contract No. EXCELLENCE/0524/0363 for the Excellence Hub project “MICROFIBRES”, awarded to PK. Generative AI tools were used  in the preparation of this manuscript to assist with minor editing, literature discovery, and review of contents. The authors assume full responsibility for all content.

\bibliographystyle{unsrtnat}
\bibliography{Clean_Bibliography}
\end{document}